\documentclass[11pt]{article}
\usepackage{multicol}
\usepackage{amsfonts}
\usepackage{latexsym,amssymb,amsmath,graphics,cite}
\usepackage{fancyhdr}
\usepackage{lipsum}
\usepackage{lineno}
\usepackage{tikz}
\usepackage{CJK}
\usepackage{graphicx}
\usepackage{multirow}
\usepackage{float}
\usepackage{caption}
\usepackage{diagbox}
\usepackage{multirow}
\usepackage{setspace}
\usepackage{appendix}
\usepackage{tabu}
\begin{document}
\newcommand{\qed}{\hphantom{.}\hfill $\Box$\medbreak}
\newcommand{\Proof}{\noindent{\bf Proof \ }}
\newcommand{\rnote}[1]{{\color{red}{\sf #1}}}

\newtheorem{theorem}{Theorem}[section]
\newtheorem{lemma}[theorem]{Lemma}
\newtheorem{proposition}[theorem]{Proposition}
\newtheorem{corollary}[theorem]{Corollary}
\newtheorem{remark}[theorem]{Remark}
\newtheorem{example}[theorem]{Example}
\newtheorem{definition}[theorem]{Definition}
\newtheorem{Construction}[theorem]{Construction}

\title{Optimal $(n, \{3,4\}, 1, Q)$-geometric orthogonal codes \\via geometric difference packings}

\author{ Huizhen Gao$^{a}$, Zihong Tian$^{a,b}$\thanks{Corresponding author. E-mail address: tianzh68@163.com.} \\
\small{$^{a}$School of Mathematical Sciences, Hebei Normal University, Shijiazhuang 050024,   China}\\
\small{$^{b}$Hebei Research Center of the Basic Discipline Pure Mathematics, Shijiazhuang 050024,   China}}

\date{}

\maketitle

\noindent {\bf Abstract:}
Geometric orthogonal codes (GOCs) originate from DNA origami self-assembly and are designed to produce distinguishable macrobonds with controlled binding {\mbox strengths.} Recently, Wang et al. introduced geometric difference packings (GDPs) and geometric {\mbox difference} families (GDFs) as tools for constructing GOCs. In this paper, we establish the equivalence between GOCs with weight distribution and GDPs with base block proportion. Using this equivalence, we prove the existence of  $(n,\{3,4\},1,Q)$-GDFs via direct constructions for $Q\in\left\{\left(\tfrac12,\tfrac12\right),\left(\tfrac23,\tfrac13\right),\left(\tfrac13,\tfrac23\right),\left(\tfrac34,\tfrac14\right),
\left(\tfrac14,\tfrac34\right)\right\}$. Consequently, we completely determine the existence of optimal $(n,\{3,4\},1,Q)$-GOCs.

\vspace{0.2cm}

\section{Introduction}
 The study of geometric orthogonal codes was motivated by their applications in a technique known as DNA origami. DNA origami is a novel approach to DNA self-assembly, with important applications in information storage, targeted drug delivery, and nanotechnology. Rothemund \cite{7} demonstrated that a long scaffold DNA strand hybridizes with complementary short DNA strands to form nanostructures via base pairing. Woo and Rothemund \cite{10} showed that by strategically positioning blunt ends on DNA origami constructs, one can guide a collection of DNA origami tiles to associate through base stacking and assemble into a desired configuration.
Gerling et al. \cite{Ger} extended the work of Woo and Rothemund from two-dimensional (2D) DNA origami to three-dimensional (3D) DNA origami.
Such geometric arrangement of blunt ends on a DNA origami structure defines a macrobond. To design collections of macrobonds for 3D DNA origami and suppress unwanted bonding caused by misalignment and mismatches, Doty and Winslow \cite{2} introduced the notion of geometric orthogonal codes.

Let $\mathbb{Z}$ be the set of integers.
 For integers $a$, $b$ and a positive integer $c$ satisfying $a \leq b$ and $a \equiv b \pmod{c}$, define $[a,b]_{c} := \{a + cj : 0 \leq j \leq (b-a)/c\}$. When $c=1$, $[a,b]_{1}$ is abbreviated to $[a,b]$. Let $n$ and $m$ be positive integers.
 An \emph  {$(n\times m,K, 1)$-geometric orthogonal code}, briefly  an $(n\times m,K,1)$-GOC, is a collection $\mathcal{C}$ of subsets (called \emph{codewords} or \emph{macrobonds}) of $[0,n-1]\times [0,m-1]$ of sizes from a set of positive integers $K$ such that:
 \begin{itemize}
\item[$(1)$] aperiodic auto-correlation:
$|B\cap(B+(s,t))|\leq 1$ for all $B\in\mathcal{C}$ and every $(s,t)\in \mathbb{Z}\times \mathbb{Z}\setminus\{(0,0)\}$;
\item[$(2)$] aperiodic cross-correlation:
$|B\cap(C+(s,t))|\leq 1$ for all $B,C\in\mathcal{C}$ with $B\neq C$ and every $(s,t)\in\mathbb{Z}\times \mathbb{Z}$,
\end{itemize}
where $B+(s,t)=\{(x+s,y+t):(x,y)\in B\}$.
When $m=1$, an $(n\times 1,K,1)$-GOC is briefly denoted by $(n,K,1)$-GOC. When $K=\{k\}$, we write $(n\times m,k,1)$-GOC instead of  $(n\times m, \{k\}, 1)$-GOC. Such GOCs are called \emph{constant-weight} when $|K|=1$ or \emph{variable-weight} when $|K|>1$.

The number of codewords of an $(n\times m,K,1)$-GOC is called its \emph{size}. For fixed $n,m,K$, let $\Phi(n\times m,K,1)$ denote the maximum size among all $(n\times m,K,1)$-GOCs.  We abbreviate $\Phi(n\times 1,K,1)$  as $\Phi(n,K,1)$. An $(n\times m,K,1)$-GOC achieving $\Phi(n\times m,K,1)$ codewords is said to be \emph{optimal}.

In general, it is challenging to determine the exact value of $\Phi(n\times m, K,1)$.
Chee et al. \cite{1} determined the exact value of $\Phi(n\times n,3,1)$ for all $n\not\in\{19,21,24\}$.
Wang et al. \cite{9} introduced the concepts of geometric difference packings (GDPs) and geometric difference families  {\mbox(GDFs),} and established an equivalence between GOCs and GDPs. Using this equivalence, they completely determined the exact value of $\Phi(n\times m,3,1)$. Liu et al. \cite{LHR} determined the exact value of $\Phi(n\times m,4,1)$ for $n,m\equiv 1\pmod{6}$ and $n,m\notin\{13,19\}$ by  perfect difference families (PDFs).
For $|K|> 1$, Su et al. \cite{8} established the existence of perfect $(n\times m, K, 1)$-GOCs for $K = \{3,4\}$ and $K = \{3,4,5\}$, except for a small number of undetermined cases when $K = \{3,4,5\}$. Recently, Gao et al. \cite{3} completely settled the remaining small parameters for $K=\{3,4,5\}$ and determined the existence of perfect $(n\times m, K, 1)$-GOCs with $K = \{3,5\}$ and $K= \{3,6\}$.

In \cite{2}, Doty and Winslow observed that certain experimental applications demand  {\mbox bonds} with unequal strengths. When every patch constituting a macrobond carries the same strength, this setting can be realized by assigning different numbers of patches to distinct macrobonds. They posed an open problem: construct macrobonds with exactly two distinct strengths $k_1$ and $k_2 \neq k_1$, where $s_1$ macrobonds have weight $k_1$ and $s_2$ macrobonds have weight $k_2$, and all macrobonds satisfy the required autocorrelation and pairwise cross-correlation conditions.
This actually imposes explicit constraints on the number of codewords of distinct weights.

Doty and Winslow \cite{2}  found that GOCs are closely related to optical orthogonal codes (OOCs). Chee et al. \cite{1} found that GOCs are also closely related to optical orthogonal signature pattern codes (OOSPCs). The main difference is that OOCs and OOSPCs are defined with periodic correlation coefficients, while GOCs are defined with aperiodic correlation coefficients. Since the correlation constraints for GOCs are slightly more relaxed, GOCs can have a larger size than OOCs and OOSPCs with the corresponding parameters \cite{1}. OOCs and OOSPCs have wide applications in communications, and many rich results have been obtained \cite{FRK,HYM,PRFT,Yang,SWCW}.
In particular, variable-weight OOCs and OOSPCs with prescribed weight distribution of codewords have attracted considerable research attention in recent years; see \cite{Buratti,4,Pan-WW,Li,Qin,14,Zhao1,Zhao2,Zhao3,Zhao4}.

Analogous to the definitions of variable-weight OOCs and OOSPCs with  weight distribution, we introduce  GOCs with  weight distribution.

Below, we always let $K = \{k_{1}, k_{2}, \dots, k_{r}\}$ be a set of integers satisfying $1< k_{1}< k_{2}< \dots< k_{r}$, and let $Q = (q_{1}, q_{2}, \dots, q_{r})$ be an $r$-tuple (weight distribution sequence) of positive rational numbers such that $\sum_{i=1}^r q_i = 1$. Here, the components of \(Q=(q_1,q_2,\dots,q_r)\) correspond in order to the weights \(K=\{k_1,k_2,\dots,k_r\}\); that is, \(q_i\) is the proportion of codewords of weight \(k_i\). An $(n\times m,K,1)$-GOC is said to be an $(n\times m,K,1)$-\emph{geometric orthogonal code with weight distribution}, briefly an $(n\times m,K,1,Q)$-GOC, if it satisfies the following property:
\begin{itemize}
\item[$(3)$] weight distribution:
$|\mathcal{C}\cap \binom{[0,n-1]\times [0,m-1]}{k_{i}}| = q_{i}|\mathcal{C}|,\quad 1\leq i\leq r.$
\end{itemize}

Write $Q = \bigl(\frac{a_{1}}{b}, \frac{a_{2}}{b}, \dots, \frac{a_{r}}{b}\bigr)$, where the $a_{i}$ are positive integers, $b=\sum_{i=1}^r a_i$, and $\gcd(a_{1}, a_{2}, $ $\dots, a_{r}) = 1$. If a code has $M$ codewords, then $b~|~M$. A \emph{balanced} $(n\times m,K,1,Q)$-GOC is an $(n\times m,K,1,Q)$-GOC for which $Q = \bigl(\frac{1}{r}, \frac{1}{r}, \dots, \frac{1}{r}\bigr)$.

Let $\Psi(n\times m, K, 1, Q)$ denote the maximum possible size among all $(n\times m, K, 1, Q)$-GOCs. A direct computation shows that
$$\Psi(n \times m,K,1,Q)\leq  \lfloor\frac{(2n-1)(2m-1)-1}{\sum_{i=1}^{r} k_{i}(k_{i}-1) q_{i}}\rfloor.$$

An $(n\times m, K, 1, Q)$-GOC is said to be \emph{optimal} if its size attains this maximum value.

When $K=\{3,4\}$, Zhou et al. \cite{13} obtained the following results.

\begin{lemma} {\rm(\!\cite{13})} \label{huang1}
For $n \in \{5, 59, 221, 275, 329, 383, 437, 491, 545, 599, 653, 707, 761, 815, 869\}$ and $m = 6t + 1$, $t \leq 1000$, $t \neq 2,3$, there exists an optimal $(n\times m,\{3,4\}, 1, (\tfrac45,\tfrac15))$-{\rm GOC.}
\end{lemma}

\begin{lemma} {\rm(\!\cite{13})} \label{huang2}
For $n \in \{6, 28, 39, 72, 270, 336, 402, 468, 534, 600, 666, 732, 798, 864, 930, \\996, 1062\}$ and $m = 6t + 1$, $t \leq 1000$, $t \neq 2,3$, there exists an optimal $(n\times m,\{3,4\}, 1, (\frac{16}{19},\frac{3}{19}))$-{\rm GOC.}
\end{lemma}

In this paper, we study the  $(n, \{3,4\}, 1, Q)$-GOCs, where $Q \in \{(\tfrac12,\tfrac12), (\tfrac23,\tfrac13), (\tfrac13,\tfrac23), (\tfrac34,\tfrac14), $ $ (\tfrac14,\tfrac34)\}$. As the main results, we establish the following theorems.

\begin{theorem}\label{th1}
Let $n$ be a positive integer. Then
$$\Psi(n, \{3,4\}, 1, (\tfrac12,\tfrac12)) =\left\{
          \begin{array}{ll}
               \lfloor\frac{2(n-1)}{9}\rfloor, &  n\equiv1,2,3,4,5\pmod{9};\\
               \lfloor\frac{2(n-1)}{9}\rfloor-1, & \text{otherwise}.
          \end{array}
       \right.
$$
 \end{theorem}

\begin{theorem}\label{th2}
Let $n$ be a  positive integer. Then
$$\Psi(n, \{3,4\}, 1, (\tfrac23,\tfrac13)) =\left\{
          \begin{array}{ll}
               \lfloor\frac{n-1}{4}\rfloor, &  n\equiv1,2,3,4\pmod{12};\\
               \lfloor\frac{n-1}{4}\rfloor-1, & n\equiv5,6,7,8\pmod{12};\\
               \lfloor\frac{n-1}{4}\rfloor-2, & \text{otherwise}.
          \end{array}
       \right.
$$
\end{theorem}

\begin{theorem}\label{th3}
Let $n$ be a positive integer. Then
$$\Psi(n, \{3,4\}, 1, (\tfrac13,\tfrac23)) =\left\{
          \begin{array}{ll}
               \lfloor\frac{n-1}{5}\rfloor, &  n\equiv1,2,3,4,5\pmod{15};\\
               \lfloor\frac{n-1}{5}\rfloor-1, & n\equiv6,7,8,9,10\pmod{15};\\
               \lfloor\frac{n-1}{5}\rfloor-2, &  \text{otherwise}.
          \end{array}
       \right.
$$
\end{theorem}

\begin{theorem}\label{th4}
Let $n$ be a positive integer. Then
$$\Psi(n, \{3,4\}, 1, (\tfrac34,\tfrac14)) =\left\{
          \begin{array}{ll}
               \lfloor\frac{4(n-1)}{15}\rfloor, &  n\equiv1,2,3,4\pmod{15};\\
               \lfloor\frac{4(n-1)}{15}\rfloor-1, & n\equiv5,6,7,8\pmod{15};\\
               \lfloor\frac{4(n-1)}{15}\rfloor-2, & n\equiv9,10,11,12\pmod{15};\\
                \lfloor\frac{4(n-1)}{15}\rfloor-3, & \text{otherwise}.
          \end{array}
       \right.
$$
\end{theorem}

\begin{theorem}\label{th5}
Let $n$ be a positive integer. Then
$$\Psi(n,\{3,4\},1,(\tfrac14,\tfrac34)) =\left\{
          \begin{array}{ll}
               \lfloor\frac{4(n-1)}{21}\rfloor, &  n\equiv1,2,3,4,5,6\pmod{21};\\
               \lfloor\frac{4(n-1)}{21}\rfloor-1, &  n\equiv7,8,9,10,11\pmod{21};\\
               \lfloor\frac{4(n-1)}{21}\rfloor-2, &  n\equiv12,13,14,15,16\pmod{21};\\
                \lfloor\frac{4(n-1)}{21}\rfloor-3, &  \text{otherwise}.
          \end{array}
       \right.
$$
 \end{theorem}

The rest of the paper is organized as follows. Section 2 introduces the notions of geometric difference packings  and geometric difference families with base block proportion, denoted by $(n\times m,K,1,Q)$-GDPs and $(n\times m,K,1,Q)$-GDFs, respectively, provides a combinatorial characterization for an $(n\times m,K,1,Q)$-GOC, and establishes the equivalence between GOCs and  GDPs. Sections 3, 4, 5, 6 and 7 present direct constructions for $(n,\{3,4\},1,Q)$-GDFs with $Q \in \bigl\{(\tfrac12,\tfrac12), (\tfrac23,\tfrac13), (\tfrac13,\tfrac23), (\tfrac34,\tfrac14), (\tfrac14,\tfrac34)\bigr\}$, respectively. As a consequence, the corresponding optimal $(n,\{3,4\},1,Q)$-GOCs are obtained. Conclusions and discussion are provided in Section 8.

\section{Combinatorial description}
In this section, we first give the definitions of geometric difference packings and geometric difference families with base block proportion. Furthermore, we provide a combinatorial description of geometric orthogonal codes with weight distribution by establishing an equivalence between such codes and geometric difference packings with base block  proportion.

For any odd positive integer $n$, let
$$[n]:=[-\frac{n-1}{2},\frac{n-1}{2}].$$
Let  $K$ be a set of positive integers. For any subset $B$ of $[n]\times [m]$, where $|B|\in K$, define the set
$$\Delta B :=\{(x_{1}-x_{2},y_{1}-y_{2}): (x_{1},y_{1}), (x_{2},y_{2})\in B, (x_{1},y_{1})\neq (x_{2},y_{2})\}\subseteq  ([n]\times [m])\backslash \{(0,0)\}$$
as the \emph{list of differences} from $B$. An \emph{$(n \times m,K,1)$-geometric difference packing} (briefly, a GDP) $\mathcal{B}$ is a collection of subsets (called \emph{base blocks}) of $[n]\times [m]$ of sizes from $K$ such that the  set $\Delta\mathcal{B}:=\bigcup_{B\in\mathcal{B}}\Delta B$ covers every nonzero element of $[n]\times [m]$ at most once. $([n]\times [m])\setminus \Delta\mathcal{B}$ is called the \emph{difference leave} or \emph{leave} of this packing. If the leave consists only of $(0,0)$, $\mathcal{B}$ is called an \emph{$(n \times m,K,1)$-geometric difference family} (briefly, a GDF). When $n=m=1$,   $\mathcal{B}$ is the empty set, the case is usually not considered.

When $m=1$, an $(n \times 1,K,1)$-GDP (or GDF) will be simply written as an  $(n ,K,1)$-GDP (or GDF).  Usually, an  $(n ,K,1)$-GDF is called an $(n ,K,1)$-\emph{perfect difference family}, briefly an $(n ,K,1)$-PDF,  which was first introduced by Bermond, Kotzig and Turgeon \cite{Be}  in connection with a problem of spacing movable antennas in radioastronomy, who used a different terminology named \emph{perfect systems of difference sets} (PSDS).
$(n, K, 1)$-PDFs are interesting not only in their own right, but also in their relation to many other combinatorial configurations such as  optical orthogonal codes \cite{11}, perfect difference matrices \cite{9}, graceful graphs \cite{HJH}, addition sequences of permutations \cite{KT} and difference triangle sets \cite{KlT}.

Kotzig and Turgeon \cite{Kotzig} determined the existence spectrum for $(n, 3, 1)$-PDFs by means of Skolem sequences. They also proved that no $(n,k,1)$-PDFs exist for $k=3$ and $n\equiv 13,19\pmod{24}$; $k=4$ and $n\in \{25,37\}$; $k=5$ and $n\equiv 21\pmod{40}$ or $n=41$. Laufer \cite{Laufer} proved that no $(81,5,1)$-PDF exists. Moreover, Bermond, Kotzig and Turgeon \cite{Be} showed that no $(n,k,1)$-PDF exists for any $k\ge 6$.
Wang and Chang \cite{50} established the existence of a $(12t+1,4,1)$-PDF for any positive integer $t\le 100$, and Ge, Miao and Sun \cite{20} established the existence for $t\le 1000$, both excluding $t=2,3$. Recently, Liu et al. \cite{LHR} completely determined the existence spectrum for
$(n, 4, 1)$-PDFs by   direct constructions.

To construct geometric orthogonal codes, we now introduce geometric difference packings and geometric difference families with base block  proportion.

Let $K=\{k_{1}, k_{2}, \dots, k_{r}\}$ and  $Q = (q_{1}, q_{2}, \dots, q_{r})$ be an $r$-tuple of positive rational numbers satisfying $\sum_{i=1}^r q_i = 1$. For an $(n \times m,K,1)$-GDP (or GDF), if the proportion of base blocks of size $k_{i}$ equals $q_{i}$ for $1 \leq i \leq r$, then this GDP (or GDF) with base block proportion  is denoted by an $(n \times m,K,1,Q)$-GDP (or GDF).
An $(n\times m,K,1,Q)$-GDP (or GDF) with $Q = \bigl(\frac{1}{r}, \frac{1}{r}, \dots, \frac{1}{r}\bigr)$ is called \emph{balanced}.

For fixed $n,m,K$ and $Q$, let $\mathrm{N}(n \times m,K,1,Q)$ denote the maximum number of base blocks among all $(n \times m,K,1,Q)$-GDPs. A direct computation shows that $$\mathrm{N}(n \times m,K,1,Q)\leq  \lfloor\frac{nm-1}{\sum_{i=1}^{r} k_{i}(k_{i}-1) q_{i}}\rfloor.$$

An $(n \times m,K,1,Q)$-GDP achieving $\mathrm{N}(n \times m,K,1,Q)$ base blocks is said to be \emph{maximal}. Clearly, an $(n \times m,K,1,Q)$-GDF is a maximal $(n \times m,K,1,Q)$-GDP with $\frac{nm-1}{\sum_{i=1}^{r} k_{i}(k_{i}-1) q_{i}}$ base blocks.

When $m=1$, an   $(n \times 1, K, 1,Q)$-GDP (or GDF) is abbreviated to an $(n, K, 1,Q)$-GDP (or GDF), and $\mathrm{N}(n \times 1,K,1,Q)$ is abbreviated to $\mathrm{N}(n,K,1,Q)$.

Let $\mathcal{C}$ be a collection of subsets of $[0,n-1]\times [0,m-1]$ of sizes from $K$. It is not convenient to check
the correctness of Conditions $(1)$ and $(2)$ in the definition of GOC. However, the difference method is very efficient to describe an $(n\times m,K,1)$-GOC. Let $\Delta B$ be the list of differences from $B$ for any $B\in\mathcal{C}$ and $\Delta\mathcal{C}=\bigcup_{B\in\mathcal{C}}\Delta B$. It is readily checked that $\mathcal{C}$ constitutes an $(n\times m,K,1)$-GOC if
$\Delta\mathcal{C}$ covers every element of $[2n-1]\times[2m-1]$ at most once.

Now we establish an equivalence between  GOCs and GDPs.

\begin{theorem}\label{dengjia}
An optimal $(n\times m,K,1,Q)$-{\rm GOC} is equivalent to a maximal $((2n-1)\times(2m-1),K,1,Q)$-{\rm GDP}. That is, $\Psi(n\times m,K,1,Q)= \mathrm{N}((2n-1)\times(2m-1),K,1,Q)$.
\end{theorem}
{\Proof} Clearly, an optimal $(n\times m,K,1,Q)$-GOC is a maximal $((2n-1)\times(2m-1),K,1,Q)$-GDP.
Conversely, suppose $\cal{B}$ is a maximal $((2n-1)\times(2m-1),K,1,Q)$-GDP. For each $B=\{(x_i,y_i):1\leq i\leq k\}\in\mathcal{B}$, let $C_B=\{(x_i-x_0,y_i-y_0):1\leq i\leq k\}$, where $x_0=\min\{x_i:1\leq i\leq k\}$ and $y_0=\min\{y_i:1\leq i\leq k\}$.   Note that by the definition of GDPs, \(0\le x_i-x_0\le n-1\) and \(0\le y_i-y_0\le m-1\) for \(1\le i\le k\). Let  ${\mathcal{C}}=\{C_B: B\in\mathcal{B}\}$. Then $\mathcal{C}$ is an optimal $(n\times m,K,1,Q)$-GOC.
\qed

An $(n\times m,K,1)$-GOC $\mathcal{C}$ is called \emph{perfect} if $\Delta\mathcal{C}=[2n-1]\times[2m-1]\setminus\{(0,0)\}$.

Clearly, a perfect GOC imposes no constraint on the number of codewords, and it may not be optimal. GOCs with weight distribution are more challenging to construct than perfect GOCs.

In \cite{8}, Su et al. established the existence of perfect $(n\times m,\{3,4\},1)$-GOCs. In Sections \ref{di3}--\ref{di7}, we establish the existence of   $(n,\{3,4\},1,Q)$-GDFs via direct constructions, where $Q\in\bigl\{(\tfrac12,\tfrac12),(\tfrac23,\tfrac13),(\tfrac13,\tfrac23),(\tfrac34,\tfrac14),
(\tfrac14,\tfrac34)\bigr\}$. These constructions are inspired by the layered difference family method of Liu et al. \cite{LHR}, which provides an effective strategy for treating difference coverage hierarchically. We adapt this technique to the setting with base block  proportion. We first derive the necessary conditions. We then present a unified formula and incorporate scattered blocks to characterize the complete structure, thereby establishing sufficiency. For several small parameter cases, explicit constructions are given in the Appendices. Finally, by virtue of the equivalence between GOCs and GDPs, we obtain the existence of optimal $(n,\{3,4\},1,Q)$-GOCs.

It should be noted that if an $(n,\{3,4\},1,(q_{1},q_{2}))$-GDF exists with $x$ base blocks, then we have
\begin{equation}\label{zong}
6q_{1}x + 12q_{2}x = n-1.
\end{equation}

\section{The existence of optimal $(n, \{3,4\},  1,(\frac{1}{2},\frac{1}{2}))$-GOCs}\label{di3}
From Equation (\ref{zong}), we have the following lemma.
\begin{lemma}\label{11}
If an $(n, \{3,4\},  1, (\frac{1}{2},\frac{1}{2}))$-{\rm GDF} exists, then $n\equiv 1 \pmod{18}$.
\end{lemma}

In the following, we establish the existence of an $(n, \{3,4\}, 1, (\tfrac12,\tfrac12))$-GDF via direct constructions. We divide our discussion into six cases. Let $n = 18s + 1$, where $s = 6t + r$ with $0 \le r \le 5$. The  $(n, \{3,4\}, 1, (\tfrac12,\tfrac12))$-GDF  contains $\frac{n-1}{9}$ base blocks, which are partitioned into two families,  together with some scattered base blocks.

The first family:
 \begin{center}
\begin{tabular}{lll}
$A_{1,i} = \{0,47t-2i-5,54t-i-4\}$;\\
$A_{2,i} = \{0,3t-3i+2,15t-i\}$;\\
$A_{3,i} = \{0,32t+2i,44t+i-2\}$;\\
$A_{4,i} = \{0,20t+3i,47t+i\}$;\\
$A_{5,i} = \{0,23t+i-2,51t+2i\}$;\\
$A_{6,i} = \{0,35t+3i-1,51t+2i+1\}$.
\end{tabular}
\end{center}

The second family:
\begin{center}
\begin{tabular}{lll}
$B_{1,i} = \{0,18t+i,42t+2i,3i\}$;&\\
$B_{2,i} = \{0,50t+i,30t+2i+1,3i+1\}$;&\\
$B_{3,i} = \{0,34t+i+1,25t+2i+1,20t+3i+2\}$;& \\
$B_{4,i} = \{0,38t+i,48t+2i,20t+3i+1\}$;& \\
$B_{5,i} = \{0,3t+i,42t+2i+1,35t+3i+1\}$;&\\
$B_{6,i} = \{0,5t+i+1,45t+2i+2,35t+3i+3\}$.\\
\end{tabular}
\end{center}

\begin{lemma}\label{s11}
There exists an $(n, \{3,4\},  1, (\frac{1}{2},\frac{1}{2}))$-{\rm GDF} for any $n\equiv1\pmod{18}$, $n>1$.
\end{lemma}
{\Proof} Let $n=18s+1$.

(1) $s=6t$.
For $t\in \{1,2\}$, all  base blocks are listed in Appendix \ref{app-A}. For $t \geq 3$, the first family and the second family contain $6t-12$ base  blocks of size $3$ and size $4$, respectively,  where $1 \leq i \leq t-2$.  The remaining $12$ scattered   base blocks  of size 3 are listed below:
\begin{center}
\begin{tabular}{lll}
$\{0,40t,54t-4\}$,&
$\{0,45t-3,45t+2\}$,&
$\{0,41t+1,45t\}$,\\
$\{0,35t,38t-2\}$,&
$ \{0,24t-1,39t+1\}$,&
$\{0,45t-2,50t-2\}$,\\
$\{0,15t,29t+1\}$,&
$ \{0,34t-1,38t-1\}$,&
$\{0,25t-1,28t-1\}$,\\
$\{0,27t,35t+1\}$,&
$\{0,32t+1,51t+1\}$,&
$\{0,25t+1,34t+1\}$. \\
\end{tabular}
\end{center}
The remaining $12$ scattered   base blocks  of size 4 are listed below:
\begin{center}
\begin{tabular}{lll}
$\{0,28t+1,42t+1,47t\}$,&
$\{0,20t,48t,54t\}$,&
$\{0,11t-1,41t,51t\}$,\\
$\{0,30t+2,42t,48t+1\}$,&
$ \{0,18t,50t-1,50t\}$,&
$\{0,27t-1,39t,51t-1\}$,\\
$\{0,7t,54t-3,54t-1\}$,&
$ \{0,23t-3,38t,48t-1\}$,&
$\{0,14t-1,34t-2,39t-1\}$,\\
$\{0,20t+2,28t+2,35t+3\}$,&
$\{0,24t-3,44t-2,47t-5\}$,&
$\{0,24t-2,38t-4,54t-2\}$.\\
\end{tabular}
\end{center}

(2) $s=6t+1$. For $t\in \{0,1,2\}$, all  base blocks are listed in Appendix \ref{app-A}. For $t \geq 3$,  the first family and the second family contain $6t-12$ base  blocks of size $3$ and size $4$, respectively,  where $1 \leq i \leq t-2$.   The remaining $13$ scattered   base blocks  of size 3 are listed below:
\begin{center}
\begin{tabular}{lll}
$\{0,5,54t+9\}$,&
$\{0,4t-1,38t\}$,&
$\{0,18t,48t+1\}$,\\
$\{0,19t-1,47t\}$,&
$ \{0,7t+1,54t-4\}$,&
$\{0,12t+1,50t-1\}$,\\
$\{0,14t-4,38t-4\}$,&
$ \{0,16t+2,41t+1\}$,&
$\{0,5t-1,47t-1\}$,\\
$\{0,6t+1,51t+1\}$,&
$\{0,20t+2,54t+1\}$,&
$\{0,23t-3,51t-1\}$,\\
$\{0,23t-2,47t-3\}$.
\end{tabular}
\end{center}
The remaining $13$ scattered   base blocks  of size 4 are listed below:
\begin{center}
\begin{tabular}{lll}
$\{0,8t,14t,48t\}$,&
$ \{0,4t,39t,54t\}$,&
$\{0,5t,32t-1,50t-2\}$,\\
$\{0,3t,30t,35t+1\}$,&
$ \{0,8t+1,15t+1,40t+1\}$,&
$\{0,9t,20t-1,54t-3\}$,\\
$\{0,1,54t+6,54t+8\}$,&
$\{0,3t-3,28t-1,48t-1\}$,&
$\{0,3t-2,44t-2,54t-2\}$,\\
$\{0,10t-1,24t-2,38t-1\}$,&
$\{0,12t-2,24t-3,54t-1\}$,&
$\{0,15t+2,35t+3,54t+3\}$,\\
$\{0,15t+3,29t+1,54t+2\}$.
\end{tabular}
\end{center}

(3) $s=6t+2$. For $t\in \{0,1,2,3,4\}$, all  base blocks are listed in Appendix \ref{app-A}. For $t \geq 5$, the first family consists of $6t-13$   base blocks of size 3, and the ranges of $i$ are: $1 \leq i \leq t-2$  for  $A_{1,i}$ and $A_{j,i}$ with $3\leq j \leq 6$; $1 \leq i \leq t-3$ for  $A_{2,i}$.  The second family consists of $6t-16$   base blocks of size 4,  and the ranges of $i$ are: $3 \leq i \leq t-2$ for $B_{1,i}$  and $B_{2,i}$; $1 \leq i \leq t-2$  for $B_{j,i}$ with $3\leq j \leq 6$. The remaining $15$ scattered   base blocks  of size 3 are listed below:
\begin{center}
\begin{tabular}{lll}
$\{0,15t,54t\}$,&
$\{0,5t,25t+2\}$,&
$\{0,8t,50t+2\}$,\\
$\{0,10t,51t\}$,&
$\{0,25t-1,50t\}$,&
$\{0,14t-1,32t+1\}$,\\
$\{0,4t-1,34t\}$,&
$ \{0,18t-2,38t-2\}$,&
$\{0,18t-1,45t-2\}$,\\
$\{0,18t,42t-2\}$,&
$\{0,18t+1,50t+1\}$,&
$\{0,20t-2,50t-2\}$,\\
$\{0,20t+1,48t\}$,&
$\{0,23t-3,51t-1\}$,&
$ \{0,14t-6,38t-4\}$.\\
\end{tabular}
\end{center}
The remaining $18$ scattered   base blocks  of size 4 are listed below:
\begin{center}
\begin{tabular}{lll}
$\{0,3t,45t,50t-1\}$,&
$\{0,11t-1,25t,45t-3\}$,&
$\{0,8t+1,28t,47t\}$,\\
$\{0,9t,24t+1,51t+1\}$,&
$ \{0,4t,42t-1,54t-3\}$,&
$\{0,6t,34t+1,41t+1\}$,\\
$\{0,1,54t+12,54t+17\}$,&
$\{0,2,54t+9,54t+15\}$,&
$\{0,3,54t+1,54t+8\}$,\\
$\{0,4,54t+10,54t+18\}$,&
$ \{0,3t-3,38t,48t-1\}$,&
$\{0,6t+1,40t,54t+2\}$,\\
$\{0,3t-2,32t-1,50t-5\}$,&
$\{0,7t+1,30t-1,54t-4\}$,&
$\{0,12t-1,24t,54t+3\}$,\\
$\{0,14t-4,30t-2,44t-2\}$,&
$\{0,14t-2,19t-1,54t-1\}$,&
$\{0,15t+3,30t+5,54t+4\}$.\\
\end{tabular}
\end{center}

(4)   $s=6t+3$. For $t\in \{0,1,\dots,6\}$, all  base blocks are listed in Appendix \ref{app-A}. For $t \geq 7$,  the first family consists of $6t-15$   base blocks of size 3, and the ranges of $i$ are:  $1 \leq i \leq t-2$  for  $A_{1,i}$ and $A_{j,i}$ with $4\leq j \leq 6$;   $1 \leq i \leq t-4$ for  $A_{2,i}$;  $1 \leq i \leq t-3$ for  $A_{3,i}$. The second family consists of $6t-19$   base blocks of size 4, and the ranges of $i$ are: $5 \leq i \leq t-2$  for  $B_{1,i}$; $4 \leq i \leq t-2$  for $B_{2,i}$; $1 \leq i \leq t-2$ for $B_{j,i}$ with $3\leq j \leq 6$. The remaining $18$ scattered   base blocks  of size 3 are listed below:
\begin{center}
\begin{tabular}{lll}
$\{0,8t,47t-1\}$, &
$\{0,14t-2,28t\}$, &
$\{0,10t,48t\}$, \\
$\{0,25t,50t+2\}$,&
$\{0,12t-2,54t+2\}$, &
$\{0,12t+1,42t+8\}$, \\
$\{0,19t-1,47t\}$, &
$\{0,8t+1,50t-1\}$, &
$\{0,14t-1,38t-2\}$,\\
$\{0,14t,42t-1\}$, &
$\{0,15t+2,42t+2\}$, &
$\{0,18t-2,38t-1\}$,\\
$\{0,18t+1,45t\}$, &
$\{0,18t+3,42t+6\}$, &
$\{0,14t-6,34t-4\}$,\\
$\{0,23t-2,51t\}$, &
$\{0,24t+1,54t+1\}$, &
$\{0,11t-1,35t+1\}$.
\end{tabular}
\end{center}
 The remaining $22$ scattered   base blocks  of size 4 are listed below:
\begin{center}
\begin{tabular}{lll}
$\{0,7t+1,41t,51t-1\}$, &
$\{0,11t,35t,50t+1\}$, &
$\{0,7t,30t-3,48t+1\}$, \\
$\{0,1,54t+5,54t+7\}$, &
$\{0,3,54t+13,54t+25\}$, &
$\{0,4,54t+16,54t+24\}$, \\
$\{0,5,54t+14,54t+23\}$, &
$\{0,6,54t+17,54t+27\}$, &
$\{0,7,54t+15,54t+26\}$, \\
$\{0,3t-3,45t-2,54t-2\}$, &
$\{0,18t-1,32t,50t\}$,&
$\{0,3t,45t-3,50t-3\}$, \\
$\{0,4t-1,34t-2,54t-3\}$, &
$\{0,4t,18t-8,42t-4\}$, &
$\{0,5t-1,30t-2,50t-5\}$, \\
$\{0,5t+1,30t+2,45t+2\}$, &
$\{0,6t+1,24t-3,54t\}$, &
$\{0,12t-1,30t+1,54t-1\}$, \\
$\{0,14t-4,20t-4,54t-4\}$, &
$\{0,15t+3,35t+3,54t+3\}$, &
$\{0,16t+2,30t+5,50t+3\}$, \\
$\{0,3t-2,32t-1,50t-7\}$.
\end{tabular}
\end{center}

(5)   $s=6t+4$. For $t\in \{0,1,\dots,7\}$, all  base blocks are listed in Appendix \ref{app-A}. For $t \geq 8$,  the first family consists of $6t-22$   base blocks of size 3, and the ranges of $i$ are: $2 \leq i \leq t-2$  for  $A_{1,i}$; $3 \leq i \leq t-5$  for  $A_{2,i}$; $3 \leq i \leq t-3$  for  $A_{3,i}$; $1 \leq i \leq t-2$  for   $A_{4,i}$ and $A_{5,i}$; $1 \leq i \leq t-3$  for  $A_{6,i}$. The second family consists of $6t-22$   base blocks of size 4, and the ranges of $i$ are: $6 \leq i \leq t-2$  for  $B_{1,i}$ and $B_{2,i}$; $1 \leq i \leq t-2$  for  $B_{j,i}$ with $3\leq j \leq 6$. The remaining $26$ scattered   base blocks  of size 3 are listed below:
\begin{center}
\begin{tabular}{lll}
$\{0,11t,45t\}$, &
$\{0,5t,47t\}$, &
$\{0,14t,41t\}$, \\
$\{0,6t+1,44t\}$, &
$\{0,7t,25t+1\}$, &
$\{0,9t,54t-3\}$, \\
$\{0,19t,47t-1\}$, &
$\{0,20t-5,50t-9\}$, &
$\{0,20t,50t-3\}$, \\
$\{0,12t+1,51t\}$, &
$\{0,12t+2,54t+1\}$, &
$\{0,20t+2,54t\}$, \\
$\{0,3t-1,51t-1\}$, &
$\{0,12t-3,42t+6\}$, &
$\{0,12t,50t-2\}$, \\
$\{0,5t+1,19t-1\}$,&
$\{0,14t+1,42t+1\}$, &
$\{0,15t-1,54t-1\}$, \\
$\{0,16t+2,50t+3\}$, &
$\{0,18t-10,48t+1\}$, &
$\{0,18t+5,42t+10\}$, \\
$\{0,20t+1,50t+2\}$, &
$\{0,14t-10,38t-7\}$,&
$\{0,23t-3,47t-3\}$, \\
$\{0,23t-2,53t-3\}$, &
$\{0,25t-1,50t-1\}$.
\end{tabular}
\end{center}
 The remaining $26$ scattered   base blocks  of size 4 are listed below:
\begin{center}
\begin{tabular}{lll}
$\{0,3t,38t,45t+2\}$,&
$\{0,4t,18t-8,48t-1\}$, &
$\{0,18t-4,32t,50t\}$,\\
$\{0,1,54t+23,54t+34\}$, &
$\{0,2,54t+10,54t+13\}$, &
$\{0,4,54t+28,54t+36\}$, \\
$\{0,5,54t+14,54t+30\}$, &
$\{0,6,54t+21,54t+35\}$, &
$\{0,7,54t+12,54t+27\}$, \\
$\{0,9,54t+16,54t+26\}$, &
$\{0,12,54t+18,54t+31\}$, &
$\{0,12t-4,30t,54t+4\}$, \\
$\{0,12t-2,40t,54t-4\}$, &
$\{0,12t-1,20t-1,54t-5\}$, &
$\{0,14t+2,24t+1,54t+3\}$, \\
$\{0,8t+1,15t+2,50t+5\}$, &
$\{0,11t-1,25t+2,45t-2\}$, &
$\{0,3t-4,30t-5,50t-11\}$, \\
$\{0,4t-1,28t+1,42t-5\}$, &
$\{0,18t+2,32t+1,50t+4\}$,&
$\{0,5t-1,20t-3,50t-5\}$, \\
$\{0,3t-3,44t-2,54t-2\}$, &
$\{0,3t-2,32t-1,50t-7\}$, &
$\{0,18t-2,24t-2,42t-3\}$, \\
$\{0,15t,30t+3,50t+1\}$,&
$\{0,15t+1,30t+5,54t+2\}$.

\end{tabular}
\end{center}

(6)  $s=6t+5$. For $t\in \{0,1,\dots,9\}$, all  base blocks are listed in Appendix \ref{app-A}. For $t \geq 10$,  the first family consists of $6t-24$   base blocks of size 3, and the ranges of $i$ are: $2 \leq i \leq t-2$  for $A_{1,i}$; $3 \leq i \leq t-7$  for $A_{2,i}$; $3 \leq i \leq t-3$  for  $A_{3,i}$;  $1 \leq i \leq t-2$  for  $A_{4,i}$ and $A_{5,i}$; $1 \leq i \leq t-3$  for $A_{6,i}$. The second family consists of $6t-24$   base blocks of size 4, and the ranges of $i$ are: $7 \leq i \leq t-2$  for  $B_{1,i}$ and $B_{2,i}$;  $1 \leq i \leq t-2$  for $B_{j,i}$ with $3\leq j \leq 6$. The remaining $29$ scattered   base blocks  of size 3 are listed below:
\begin{center}
\begin{tabular}{llll}
$\{0,25t,50t+2\}$,&
$\{0,7t,18t-1\}$, &
$\{0,8t,42t-1\}$, \\
$\{0,4t,18t-10\}$, &
$\{0,5t-1,50t-5\}$, &
$\{0,20t-3,50t\}$, \\
$\{0,14t,38t-2\}$, &
$\{0,15t-2,34t-2\}$, &
$\{0,15t,50t+1\}$, \\
$\{0,15t+1,42t\}$, &
$\{0,14t-8,38t-4\}$, &
$\{0,14t-2,54t-2\}$, \\
$\{0,12t-2,54t-4\}$, &
$\{0,12t-1,42t+10\}$, &
$\{0,14t-14,44t-1\}$, \\
$\{0,14t-12,38t-7\}$, &
$\{0,15t+2,54t+2\}$, &
$\{0,15t+3,50t+6\}$, \\
$\{0,16t+2,54t+1\}$, &
$\{0,18t-12,50t-11\}$, &
$\{0,18t-6,42t-6\}$, \\
$\{0,18t-2,48t-1\}$, &
$\{0,18t+6,42t+12\}$, &
$\{0,19t-1,54t-1\}$, \\
$\{0,20t-7,50t-13\}$, &
$\{0,20t-6,50t+3\}$, &
$\{0,5t+1,47t-3\}$, \\
$\{0,20t+1,45t+2\}$, &
$\{0,6t+1,51t-1\}$.
\end{tabular}
\end{center}
The remaining $29$ scattered   base blocks  of size 4 are listed below:
\begin{center}
\begin{tabular}{lll}
$\{0,10t,24t+3,48t\}$, &
$\{0,6t,24t+2,47t\}$, &
$\{0,15t+4,18t,45t\}$, \\
$\{0,5t,20t-1,50t-3\}$, &
$\{0,11t,20t,50t-1\}$, &
$\{0,12t-4,30t,53t-3\}$, \\
$\{0,3t-1,47t-1,54t\}$, &
$\{0,3t,28t-1,42t+1\}$, &
$\{0,18t+1,32t,50t+5\}$,\\
$\{0,1,54t+18,54t+38\}$, &
$\{0,2,54t+36,54t+44\}$, &
$\{0,3,54t+9,54t+13\}$, \\
$\{0,5,54t+19,54t+28\}$, &
$\{0,6,54t+31,54t+45\}$, &
$\{0,7,54t+15,54t+33\}$, \\
$\{0,10,54t+21,54t+40\}$, &
$\{0,11,54t+27,54t+43\}$, &
$\{0,12,54t+24,54t+41\}$, \\
$\{0,3t-2,32t-1,50t-9\}$, &
$\{0,3t-3,47t-5,54t-3\}$, &
$\{0,14t+4,28t,42t+6\}$, \\
$\{0,12t-3,42t+4,54t+5\}$, &
$\{0,8t+1,32t+2,50t-2\}$, &
$\{0,12t,40t+1,54t-5\}$, \\
$\{0,14t+1,34t-4,48t+1\}$, &
$\{0,12t+2,30t+5,54t+4\}$,&
$\{0,13,54t+20,54t+35\}$, \\
$\{0,20t-4,30t-5,50t-7\}$,&
$\{0,4t-1,34t+1,54t+3\}$.
\end{tabular}
\end{center}

The conclusion holds.
\qed

\noindent {\bf Remark}
Let $\mathcal{B}$ be the set of   base blocks of an  $(n,K,1,Q)$-{\rm GDF}.
For a base block $B\in \mathcal{B}$, if $x,y\in B$ and $x>y$, we call $x-y$ a positive difference from $B$, and $y-x $ a negative difference from $B$. The collection of all positive differences (resp.\ negative differences) in $\Delta B$ is denoted by $\Delta^+ B$ (resp.\ $\Delta^- B$). Write
$\Delta^+ \mathcal{B} = \bigcup_{B\in\mathcal{B}} \Delta^+ B,\quad \Delta^- \mathcal{B} = \bigcup_{B\in\mathcal{B}} \Delta^- B.$
Then $\Delta \mathcal{B} = \Delta^+ \mathcal{B} \cup \Delta^- \mathcal{B}=[n]\backslash \{0\}$.

 To illustrate the verification, we take the positive differences of the construction in Lemma~\ref{s11}(1) as an example to demonstrate its validity.  For $t \in \{1,2\}$,  the verification was performed by computer.  The Python script is provided in Appendix \ref{app-F} $(2)$. For $t \geq 3$, we list all positive differences from $A_{j,i}$ and  $B_{j,i}$   with $1 \leq j \leq 6$, where $1 \leq i \leq t-2$, together with the remaining scattered base blocks in Appendix \ref{app-F} $(1)$, in which  $\Delta^+ A_{j}= \bigcup_{i=1}^{t-2} \Delta^+ A_{j,i}, \Delta^+ B_{j}= \bigcup_{i=1}^{t-2} \Delta^+ B_{j,i}.$   From the listed differences, one can see that the required set of positive differences $[1, \frac{n-1}{2}]$ is covered.

 In each of the remaining cases, direct calculation from the stated block formulas and index ranges shows that the positive differences partition $[1, \frac{n-1}{2}]$, with every difference occurring exactly once, and that the numbers of base blocks of each size have the prescribed proportion. The analogous verifications are omitted.\vspace{0.2cm}

\noindent {\bf \emph{Proof of Theorem} \ref{th1}}
Let $n = 18s + r$ with $s \ge 0$ and $r \in \{1,3,5,7,9,11,13,15,17\}$. If $r = 1$, that is, $n \equiv 1 \pmod{18}$, then an $(n, \{3,4\}, 1, (\tfrac12,\tfrac12))$-GDF exists by Lemma \ref{s11}. This yields a maximal $(n, \{3,4\}, 1, (\tfrac12,\tfrac12))$-GDP with $\frac{n-1}{9}=2s$ base blocks; denote the collection of these base blocks by $\mathcal{F}$. For $r \in \{3,5,7,9\}$, $\mathrm{N}(n, \{3,4\}, 1, (\tfrac12,\tfrac12)) \leq \lfloor \frac{n-1}{9} \rfloor = 2s$, i.e., a maximal $(n, \{3,4\}, 1, (\tfrac12,\tfrac12))$-GDP has $2s$ base blocks, and we may take $\mathcal{F}$ as its set of base blocks.
For $r \in \{11,13,15,17\}$, $\mathrm{N}(n, \{3,4\}, 1, (\tfrac12,\tfrac12)) \le \lfloor \frac{n-1}{9} \rfloor = 2s+1$.
Since the proportion constraint is $Q=(\tfrac12,\tfrac12)$, a maximal $(n, \{3,4\}, 1, (\tfrac12,\tfrac12))$-GDP still contains $2s$ base blocks, and we may also take $\mathcal{F}$ as its set of base blocks.

Therefore, by Theorem \ref{dengjia}, the conclusion  holds.
\qed

\section{The existence of  optimal $(n, \{3,4\},  1, (\frac{2}{3},\frac{1}{3}))$-GOCs}
From Equation (\ref{zong}), we have the following lemma.
\begin{lemma}\label{21}
If an $(n, \{3,4\},  1, (\frac{2}{3},\frac{1}{3}))$-{\rm GDF} exists, then $n\equiv1\pmod{24}$.
\end{lemma}

In the following, we establish the existence of an $(n, \{3,4\}, 1, (\frac{2}{3},\frac{1}{3}))$-GDF via direct constructions. We divide our discussion into  twelve cases. Let $n = 24s + 1$, where $s=12t+r$ with $0 \le r \le 11$. The  $(n, \{3,4\}, 1, (\frac{2}{3},\frac{1}{3}))$-GDF  contains $\frac{n-1}{8}$ base blocks, which are partitioned into two families,  together with some scattered base blocks.

The first family:
 \begin{center}
\begin{tabular}{lll}
$A_{1,i} = \{0,66t-2i+a_{1},78t+2i+b_{1}\}$;\\
$A_{2,i} = \{0,72t-2i+a_{2},72t+2i+b_{2}\}$;\\
$A_{3,i} = \{0,90t-2i+a_{3},102t+2i+b_{3}\}$;\\
$A_{4,i} = \{0,96t-2i+a_{4},96t+2i+b_{4}\}$;\\
$A_{5,i} = \{0,114t-3i+a_{5},~114t+3i+b_{5}\}$;&\\
$A_{6,i} = \{0,114t-3i+a_{6},~126t+3i+b_{6}\}$;&\\
$A_{7,i} = \{0,120t-3i+a_{7},~132t+3i+b_{7}\}$;& \\
$A_{8,i} = \{0,126t-3i+a_{8},~126t+3i+b_{8}\}$;& \\
$A_{9,i} = \{0,126t-3i+a_{9},~138t+3i+b_{9}\}$;&\\
$A_{10,i} = \{0,138t-3i+a_{10},~138t+3i+b_{10}\}$.\\
\end{tabular}
\end{center}

The second family:
\begin{center}
\begin{tabular}{lll}
$B_{1,i} = \{0,24t+i+c_{1}, 60t+2i+c_{2}, 108t+3i+c_{3} \}$.
\end{tabular}
\end{center}

\begin{lemma}\label{s21}
There exists an $(n, \{3,4\},  1, (\frac{2}{3},\frac{1}{3}))$-GDF for any $n\equiv1\pmod{24}$, $n>1$.
\end{lemma}
{\Proof} Let $n=24s+1$.

(1)  $s=12t$.  The first family consists of $24t-10$   base blocks of size 3, and the ranges of $i$ are: $1 \leq i \leq3t-1$ for $A_{j,i}$ with $1\leq j \leq 4$; and  $1 \leq i \leq2t-1$ for $A_{j,i}$ with $5\leq j \leq 10$.  The second family consists of $12t$   base blocks of size 4, where $1 \leq i \leq 12t$. The remaining $10$ scattered   base blocks of size 3 are listed below:
\begin{center}
\begin{tabular}{lll}
$\{0,72t-3,96t-3\}$,&
$\{0,78t-3,78t-1\}$,&
$\{0,96t-5,96t+1\}$,\\
$\{0,96t-1,108t-1\}$,&
$ \{0,108t+1,120t+2\}$,&
$\{0,114t-1,126t-2\}$,\\
$\{0,114t+2,138t+1\}$,&
$ \{0,126t-5,126t+4\}$,&
$\{0,126t+1,126t+2\}$,\\
$\{0,132t+2,132t+5\}$.\\
\end{tabular}
\end{center}

(2)   $s=12t+1$. For $t=0$, all   base blocks are listed in  Appendix \ref{app-B}. For $t\geq 1$, the first family consists of $24t-10$   base blocks of size 3, and the ranges of $i$ are:  $1 \leq i \leq3t-1$ for $A_{j,i}$ with $1\leq j \leq 4$; and  $1 \leq i \leq2t-1$ for $A_{j,i}$ with $5\leq j \leq 10$.  The second family consists of $12t+1$   base blocks of size 4, where $1 \leq i \leq 12t+1$. The remaining $12$ scattered   base blocks of size 3 are listed below:
\begin{center}
\begin{tabular}{lll}
$\{0,72t+2,72t+8\}$,&
$\{0,72t+4,96t+6\}$,&
$\{0,72t+6,84t+6\}$,\\
$\{0,84t+8,108t+8\}$,&
$ \{0,108t+10,108t+11\}$,&
$\{0,108t+14,132t+13\}$,\\
$\{0,108t+17,132t+10\}$,&
$ \{0,114t+10,114t+17\}$,&
$\{0,114t+13,138t+14\}$,\\
$\{0,120t+13,132t+16\}$,&
$ \{0,120t+17,132t+14\}$,&
$\{0,102t+6,102t+8\}$.
\end{tabular}
\end{center}

(3)  $s=12t+2$.  For $t=0$, all   base blocks  are listed in Appendix \ref{app-B}.  For $t\geq 1$, the first family consists of $24t-8$   base blocks of size 3, and the first four classes in the first family are replaced by the following three classes.
 \begin{center}
\begin{tabular}{lll}
$A^{'}_{1,i} = \{0,60t+2i+9,84t-2i+13\}$, & $1 \leq i \leq6t$;\\
$A^{'}_{2,i} = \{0,84t+2i+15,108t-2i+17\}$, & $1 \leq i \leq3t-1$;\\
$A^{'}_{3,i} = \{0,90t+2i+13,102t-2i+15\}$,  & $1 \leq i \leq3t-1$.\\
\end{tabular}
\end{center}
And the range of $i$ for $A_{j,i}$ with $5 \leq j \leq 10$ is $1 \leq i \leq2t-1$. The second family consists of $12t+2$   base blocks of size 4, where $1 \leq i \leq 12t+2$.  The remaining $12$ scattered   base blocks of size 3 are listed below:
\begin{center}
\begin{tabular}{lll}
$\{0,72t+11,96t+13\}$,&
$\{0,84t+13,96t+15\}$,&
$\{0,84t+15,108t+19\}$,\\
$\{0,102t+15,102t+17\}$,&
$ \{0,114t+14,114t+19\}$,&
$\{0,114t+17,138t+20\}$,\\
$\{0,114t+20,138t+17\}$,&
$ \{0,120t+19,132t+14\}$,&
$\{0,120t+22,144t+23\}$,\\
$\{0,120t+25,144t+20\}$,&
$ \{0,120t+28,132t+25\}$,&
$\{0,132t+17,144t+22\}$.
\end{tabular}
\end{center}

(4)   $s=12t+3$.  For $t=0$, all   base blocks are listed in Appendix \ref{app-B}. For $t\geq 1$, the first family consists of $24t$   base blocks of size 3, and the first four classes in the first family are replaced by the following three classes.
 \begin{center}
\begin{tabular}{lll}
$A^{'}_{1,i} = \{0,72t-2i+18,72t+2i+18\}$, & $1 \leq i \leq6t+1$;\\
$A^{'}_{2,i} = \{0,96t-2i+24,96t+2i+26\}$, & $1 \leq i \leq3t-1$;\\
$A^{'}_{3,i} = \{0,90t-2i+22,102t+2i+24\}$,  & $1 \leq i \leq3t$.\\
\end{tabular}
\end{center}
And the range of $i$ for  $A_{j,i}$ with $5 \leq j \leq 10$ is $1 \leq i \leq2t$.  The second family consists of $12t+3$   base blocks of size 4, where $1 \leq i \leq 12t+3$.  The remaining $6$ scattered   base blocks of size 3 are listed below:
\begin{center}
\begin{tabular}{lll}
$\{0,72t+18,96t+24\}$,&
$\{0,90t+22,90t+24\}$,&
$\{0,96t+26,108t+28\}$,\\
$\{0,114t+26,126t+31\}$,&
$ \{0,126t+29,126t+32\}$,&
$\{0,132t+34,144t+35\}$.
\end{tabular}
\end{center}

(5)   $s=12t+4$. For $t=0$, all   base blocks are listed in Appendix \ref{app-B}. For $t\geq 1$, the first family consists of $24t$   base blocks of size 3,  and the ranges of $i$ are:  $1 \leq i \leq3t$ for $A_{j,i}$ with $1\leq j \leq 4$; and  $1 \leq i \leq2t$ for $A_{j,i}$ with $5\leq j \leq 10$.  The second family consists of $12t+4$   base blocks of size 4, where $1 \leq i \leq 12t+4$. The remaining $8$ scattered   base blocks of size 3 are listed below:
\begin{center}
\begin{tabular}{lll}
$\{0,66t+21,90t+27\}$,&
$\{0,72t+23,96t+31\}$,&
$\{0,84t+25,96t+29\}$,\\
$\{0,108t+35,108t+37\}$,&
$ \{0,108t+33,132t+40\}$,&
$\{0,114t+38,138t+43\}$,\\
$\{0,114t+41,138t+44\}$,&
$ \{0,144t+46,144t+47\}$.
\end{tabular}
\end{center}

(6)   $s=12t+5$. For $t=0$, all   base blocks are listed in Appendix \ref{app-B}. For $t\geq 1$, the first family consists of $24t$   base blocks of size 3,  and the ranges of $i$ are:  $1 \leq i \leq3t$ for $A_{j,i}$ with $1\leq j \leq 4$; and  $1 \leq i \leq2t$ for $A_{j,i}$ with $5\leq j \leq 10$.  The second family consists of $12t+5$   base blocks of size 4, where $1 \leq i \leq 12t+5$. The remaining $10$ scattered   base blocks of size 3 are listed below:
\begin{center}
\begin{tabular}{lll}
$\{0,72t+26,72t+32\}$,&
$\{0,72t+28,96t+38\}$,&
$\{0,72t+30,84t+34\}$,\\
$\{0,84t+36,108t+44\}$,&
$\{0,102t+40,102t+42\}$,&
$\{0,114t+47,126t+52\}$,\\
$\{0,120t+46,132t+55\}$,&
$\{0,120t+49,132t+56\}$,&
$\{0,126t+50,126t+53\}$,\\
$\{0,138t+58,138t+59\}$.
\end{tabular}
\end{center}

(7)   $s=12t+6$. For $t=0$, all  base blocks are listed in Appendix \ref{app-B}. For $t\geq 1$, the first family consists of $24t-1$   base blocks of size 3, and the ranges of $i$ are:   $1 \leq i \leq 3t$ for $A_{j,i}$ with $1 \leq j \leq 3$; $1 \leq i \leq3t-1$ for $A_{4,i}$; and $1 \leq i \leq2t$ for $A_{j,i}$ with $5 \leq j \leq 10$.   The second family consists of $12t+6$   base blocks of size 4, where $1 \leq i \leq 12t+6$. The remaining $13$ scattered   base blocks of size 3 are listed below:
\begin{center}
\begin{tabular}{lll}
$\{0,72t+31,72t+37\}$,&
$\{0,72t+33,96t+41\}$,&
$\{0,84t+39,96t+43\}$,\\
$\{0,102t+45,102t+47\}$,&
$\{0,84t+41,108t+53\}$,&
$\{0,108t+51,108t+55\}$,\\
$\{0,72t+35,96t+45\}$,&
$\{0,108t+49,120t+58\}$,&
$\{0,114t+56,126t+61\}$,\\
$\{0,126t+59,138t+70\}$,&
$\{0,126t+62,126t+65\}$,&
$\{0,126t+64,138t+71\}$,\\
$\{0,132t+67,132t+68\}$.
\end{tabular}
\end{center}

(8)   $s=12t+7$.  For $t=0$, all  base blocks are listed in Appendix \ref{app-B}. For $t\geq 1$, the first family consists of $24t-2$   base blocks of size 3, and the ranges of $i$ are:  $1\leq i \leq 3t-1$ for $A_{1,i}$ and $A_{4,i}$;  $1 \leq i \leq 3t$ for $A_{2,i}$ and $A_{3,i}$; and $1 \leq i \leq2t$ for $A_{j,i}$ with $5 \leq j \leq 10$.  The second family consists of $12t+7$   base blocks of size 4, where $1 \leq i \leq 12t+7$. The remaining $16$ scattered   base blocks of size 3 are listed below:
\begin{center}
\begin{tabular}{lll}
$\{0,72t+40,84t+44\}$,&
$\{0,72t+42,96t+48\}$,&
$\{0,72t+38,96t+46\}$,\\
$\{0,60t+36,84t+46\}$,&
$\{0,84t+42,108t+54\}$,&
$\{0,72t+36,96t+50\}$,\\
$\{0,102t+50,102t+52\}$,&
$\{0,108t+60,108t+64\}$,&
$\{0,108t+56,108t+62\}$,\\
$\{0,132t+76,132t+77\}$,&
$\{0,132t+80,144t+83\}$,&
$\{0,108t+65,120t+70\}$,\\
$\{0,120t+67,132t+74\}$,&
$\{0,126t+73,138t+82\}$,&
$\{0,114t+68,138t+79\}$,\\
$\{0,108t+58,132t+71\}$.

\end{tabular}
\end{center}

(9)   $s=12t+8$.   For $t=0$, all  base blocks are listed in Appendix \ref{app-B}. For $t\geq 1$, the first family consists of $24t+4$   base blocks of size 3, and the ranges of $i$ are: $1 \leq i \leq3t+1$ for $A_{j,i}$ with $1\leq j \leq 4$; and  $1 \leq i \leq2t$ for $A_{j,i}$ with $5\leq j \leq 10$.  The second family consists of $12t+8$   base blocks of size 4, where $1 \leq i\leq 12t+8$. The remaining $12$ scattered   base blocks of size 3 are listed below:
\begin{center}
\begin{tabular}{lll}
$\{0,66t+43,90t+57\}$,&
$\{0,72t+47,96t+63\}$,&
$\{0,84t+53,96t+61\}$,\\
$\{0,108t+71,108t+73\}$,&
$\{0,108t+69,120t+76\}$,&
$\{0,108t+74,120t+79\}$,\\
$\{0,114t+77,126t+92\}$,&
$\{0,120t+80,132t+91\}$,&
$\{0,120t+82,144t+95\}$,\\
$\{0,120t+83,120t+86\}$,&
$\{0,126t+85,138t+94\}$,&
$\{0,126t+88,126t+89\}$.\\
\end{tabular}
\end{center}

(10)   $s=12t+9$.   For $t=0$, all  base blocks are listed in Appendix \ref{app-B}. For $t\geq 1$, the first family consists of $24t+3$   base blocks of size 3, and the ranges of $i$ are:  $1 \leq i \leq 3t+1$ for $A_{j,i}$ with $1\leq j \leq 3$; $1 \leq i \leq3t$ for $A_{4,i}$;   and $1 \leq i \leq2t$ for $A_{j,i}$ with $5\leq j \leq 10$.  The second family consists of $12t+9$   base blocks of size 4, where $1 \leq i \leq 12t+9$. The remaining $15$ scattered   base blocks of size 3 are listed below:
\begin{center}
\begin{tabular}{lll}
$\{0,96t+64,96t+70\}$,&
$\{0,72t+50,96t+68\}$,&
$\{0,78t+54,90t+62\}$,\\
$\{0,78t+56,102t+72\}$,&
$\{0,96t+66,108t+76\}$,&
$\{0,108t+80,108t+82\}$,\\
$\{0,108t+78,120t+91\}$,&
$\{0,108t+83,132t+100\}$,&
$\{0,108t+85,120t+86\}$,\\
$\{0,114t+88,138t+103\}$,&
$\{0,126t+89,138t+98\}$,&
$\{0,126t+92,126t+97\}$,\\
$\{0,126t+94,138t+101\}$,&
$\{0,138t+95,138t+106\}$,&
$\{0,138t+104,138t+107\}$.\\
\end{tabular}
\end{center}

(11)   $s=12t+10$. The first family consists of $24t+12$   base blocks of size 3, and the first four classes in the first family are replaced by the following three classes.
 \begin{center}
\begin{tabular}{lll}
$A^{'}_{1,i} = \{0,60t+2i+49,84t-2i+69\}$, & $1 \leq i \leq6t+4$;\\
$A^{'}_{2,i} = \{0,84t+2i+71,108t-2i+89\}$, & $1 \leq i \leq3t+1$;\\
$A^{'}_{3,i} = \{0,90t+2i+73,102t-2i+83\}$,  & $1 \leq i \leq3t+1$.\\
\end{tabular}
\end{center}
And the range of $i$ for $A_{j,i}$ with $5 \leq j \leq 10$ is $1 \leq i \leq2t+1$. The second family consists of $12t+10$   base blocks of size 4, where $1 \leq i \leq 12t+10$. The remaining $8$ scattered   base blocks of size 3 are listed below:
\begin{center}
\begin{tabular}{lll}
$\{0,72t+59,96t+77\}$,&
$\{0,84t+69,96t+79\}$,&
$\{0,84t+71,108t+91\}$,\\
$\{0,102t+83,102t+85\}$,&
$ \{0,108t+89,120t+98\}$,&
$\{0,114t+97,138t+116\}$,\\
$\{0,120t+101,132t+112\}$,&
$ \{0,120t+103,132t+110\}$.
\end{tabular}
\end{center}

(12)   $s=12t+11$.   For $t=0$, all  base blocks are listed in Appendix \ref{app-B}. For $t\geq 1$, the first family consists of $24t+8$   base blocks of size 3, and the ranges of $i$ are:   $1 \leq i \leq 3t$ for $A_{1,i}$;  $1 \leq i \leq3t+1$ for $A_{2,i}$ and $A_{3,i}$;  $2 \leq i \leq 3t+1$ for $A_{4,i}$;  $1 \leq i \leq2t+1$ for $A_{j,i}$  with $5 \leq j \leq 10$.  The second family consists of $12t+11$   base blocks of size 4, where $1 \leq i \leq 12t+11$. The remaining $14$ scattered   base blocks of size 3 are listed below:
\begin{center}
\begin{tabular}{lll}
$\{0,72t+66,96t+80\}$,&
$\{0,72t+64,84t+72\}$,&
$\{0,60t+56,84t+74\}$,\\
$\{0,72t+60,96t+82\}$,&
$\{0,84t+70,108t+90\}$,&
$\{0,72t+62,96t+78\}$,\\
$\{0,102t+84,102t+86\}$,&
$\{0,108t+92,108t+98\}$,&
$\{0,108t+96,108t+100\}$,\\
$\{0,108t+94,120t+109\}$,&
$\{0,120t+107,120t+110\}$,&
$\{0,120t+113,144t+130\}$,\\
$\{0,126t+115,138t+128\}$,&
$\{0,126t+118,126t+119\}$.
\end{tabular}
\end{center}\vspace{0.3cm}

For convenience in verifying the base block structures, we provide the following two tables.

\begin{table}[H]
\caption{Parameter  values of $a_j,b_j$ and $c_l$ for the block formulas in Lemma \ref{s21}}\label{1}
\centering
\begin{spacing}{1}
{\small\begin{tabular}{|c|c|c|c|c|c|c|c|c|c|c|c|}
\hline
\ $s \equiv \pmod{12}$&  $a_{1}$ &   $a_{2}$  & $a_{3}$ &  $a_{4}$  &  $b_{1}$  &   $b_{2}$  & $b_{3}$ &  $b_{4}$ &  $c_{1}$  &   $c_{2}$  & $c_{3}$ \\
\hline
$0~$ & $-1$  &$-3$ & $-3$ & $-5$ & $-1$   &$-3$ & $-1$ & $1$ &$0$ & $0$ & $0$\\
\hline
$1~$ & $4$  &$2$ & $8$ & $6$ & $6$   &$8$ & $8$ & $6$ &$2$ & $5$ & $9$\\
\hline
$2~$ & $-$  &$-$ & $-$ & $-$ & $-$   &$-$ & $-$ & $-$ &$4$ & $10$ & $18$\\
\hline
$3~$ & $-$  &$-$ & $-$ & $-$ & $-$   &$-$ & $-$ & $-$ &$6$ & $15$ & $27$\\
\hline
$4~$ & $21$  &$23$ & $27$ & $29$ & $23$   &$23$ & $31$ & $31$ &$8$ & $20$ & $36$\\
\hline
$5~$ & $26$  &$26$ & $38$ & $38$ & $32$   &$32$ & $42$ & $38$ &$10$ & $25$ & $45$\\
\hline
$6~$ & $31$  &$31$ & $43$ & $41$ & $37$   &$37$ & $47$ & $45$ &$12$ & $30$ & $54$\\
\hline
$7~$ & $36$  &$36$ & $48$ & $46$ & $42$   &$42$ & $52$ & $50$ &$14$ & $35$ & $63$\\
\hline
$8~$ & $43$  &$47$ & $57$ & $61$ & $49$   &$47$ & $65$ & $63$ &$16$ & $40$ & $72$\\
\hline
$9~$ & $48$  &$50$ & $62$ & $64$ & $56$   &$50$ & $72$ & $70$ &$18$ & $45$ & $81$\\
\hline
$10~$ & $-$  &$-$ & $-$ & $-$ & $-$   &$-$ & $-$ & $-$ &$20$ & $50$ & $90$\\
\hline
$11~$ & $58$  &$60$ & $78$ & $80$ & $68$   &$66$ & $86$ & $80$ &$22$ & $55$ & $99$\\
\hline
\end{tabular}}
\end{spacing}
\end{table}

\begin{table}[H]
\caption{Parameter  values of $a_j,b_j$ for the block formulas in Lemma \ref{s21}}\label{2}
\centering
\begin{spacing}{1}
{\small\begin{tabular}{|c|c|c|c|c|c|c|c|c|c|c|c|c|}
\hline
\ $s\equiv \pmod{12}$&  $a_{5}$ &  $a_{6}$   &  $a_{7}$  & $a_{8}$ & $a_{9}$  &  $a_{10}$ &  $b_{5}$ &  $b_{6}$   &  $b_{7}$  & $b_{8}$ & $b_{9}$  &  $b_{10}$  \\
\hline
$0~$ & $-1$  &$1$ & $2$ & $-5$ & $2$ & $1$ & $-2$  &$2$ & $5$ & $4$ & $1$ & $2$\\
\hline
$1~$ & $10$  &$17$ & $13$ & $17$ & $13$ & $14$ & $17$  &$10$ & $16$ & $14$ & $14$ & $13$\\
\hline
$2~$ & $14$  &$19$ & $20$ & $28$ & $17$ & $25$ & $19$  &$14$ & $17$ & $25$ & $22$ & $20$\\
\hline
$3~$ & $31$  &$26$ & $31$ & $29$ & $31$ & $35$ & $26$  &$31$ & $34$ & $32$ & $32$ & $34$\\
\hline
$4~$ & $38$  &$40$ & $44$ & $40$ & $44$ & $43$ & $37$  &$41$ & $41$ & $37$ & $43$ & $44$\\
\hline
$5~$ & $46$  &$47$ & $46$ & $50$ & $52$   &$59$ & $47$ & $52$ &$55$ & $53$ & $59$ & $58$\\
\hline
$6~$ & $56$  &$58$ & $59$ & $61$ & $59$   &$70$ & $55$ & $65$ &$68$ & $64$ & $70$ & $71$\\
\hline
$7~$ & $67$  &$68$ & $67$ & $71$ & $73$   &$83$ & $68$ & $73$ &$76$ & $68$ & $80$ & $82$\\
\hline
$8~$ & $76$  &$77$ & $76$ & $89$ & $85$   &$95$ & $77$ & $88$ &$91$ & $92$ & $92$ & $94$\\
\hline
$9~$ & $88$  &$86$ & $91$ & $89$ & $94$   &$95$ & $83$ & $97$ &$100$ & $92$ & $107$ & $106$\\
\hline
$10~$ & $97$  &$95$ & $103$ & $107$ & $109$   &$116$ & $92$ & $106$ &$112$ & $104$ & $116$ & $115$\\
\hline
$11~$ & $104$  &$106$ & $107$ & $115$ & $119$   &$127$ & $103$ & $119$ &$122$ & $118$ & $124$ & $128$\\
\hline
\end{tabular}}
\end{spacing}
\end{table}

 The conclusion holds.
 \qed\vspace{0.2cm}

\noindent {\bf \emph{Proof of Theorem} \ref{th2}}\
Let $n=24s + r$ with $s\geq 0$ and $r\in\{1,3,5,7,9,11,13,15,17,19,21,$ $23\}$. If $r=1$, that is, $n \equiv 1 \pmod{24}$, then an $(n, \{3,4\}, 1, (\frac{2}{3},\frac{1}{3}))$-GDF exists by Lemma \ref{s21}. This yields a maximal $(n, \{3,4\}, 1, (\frac{2}{3},\frac{1}{3}))$-GDP with $\frac{n-1}{8}=3s$ base blocks; denote the collection of these base blocks by $\mathcal{F}$. For $r \in \{3,5,7\}$,  $\mathrm{N}(n, \{3,4\}, 1, (\frac{2}{3},\frac{1}{3}))\leq \lfloor\frac{n-1}{8}\rfloor=3s$, i.e., a maximal $(n, \{3,4\}, 1, (\frac{2}{3},\frac{1}{3}))$-GDP has $3s$ base blocks,  and we may take $\mathcal{F}$ as its set of base blocks.
For $r\in\{9,11,13,15\}$,  $\mathrm{N}(n, \{3,4\}, 1, (\frac{2}{3},\frac{1}{3}))\leq \lfloor\frac{n-1}{8}\rfloor=3s+1$.
For $r\in\{17,19,21,23\}$, $\mathrm{N}(n, \{3,4\}, 1, (\frac{2}{3},\frac{1}{3}))\leq \lfloor\frac{n-1}{8}\rfloor=3s+2$.
Since the proportion constraint is $Q=(\frac{2}{3},\frac{1}{3})$, a maximal $(n, \{3,4\}, 1, (\frac{2}{3},\frac{1}{3}))$-GDP still contains $3s$ base blocks, and we may also take $\mathcal{F}$ as its set of base blocks.

Therefore, by Theorem \ref{dengjia}, the conclusion  holds.
\qed

\section{The existence of optimal $(n, \{3,4\},  1,(\frac{1}{3},\frac{2}{3}))$-GOCs}
From Equation (\ref{zong}), we have the following lemma.
\begin{lemma}\label{12}
If an $(n, \{3,4\},  1,(\frac{1}{3},\frac{2}{3}))$-{\rm GDF} exists, then $n\equiv 1 \pmod{30}$.
\end{lemma}

In the following, we establish the existence of an $(n, \{3,4\},  1,(\frac{1}{3},\frac{2}{3}))$-GDF via direct constructions. We divide our discussion into two cases. Let $n=30s+1$, where $s=2t+r$ with $0\leq r \leq 1$. The $(n, \{3,4\},  1,(\frac{1}{3},\frac{2}{3}))$-GDF contains $\frac{n-1}{10}$ base blocks.

\begin{lemma}\label{s12}
There exists an  $(n, \{3,4\},  1,(\frac{1}{3},\frac{2}{3}))$-{\rm GDF} for any $n\equiv1\pmod{30}$, $n>1$.
\end{lemma}
{\Proof} Let $n=30s+1$.

(1)  $s=2t$.  For $t\in \{1,2,3\}$, all base blocks are listed in Appendix \ref{app-C}. For $t\geq4$, there are $2t$ base blocks of size 3.
\begin{center}
\begin{tabular}{lll}
$\{0,18t+i-1,28t-2i\}$, &$1\le i\le t-1$; \\
$\{0,21t+i+1,24t-2i-6\}$,& $0\le i\le t-4$;\\
\end{tabular}
\end{center}

\begin{center}
 $\{0,3t-4,3t-2\}$,\
$\{0,17t-2,24t+1\}$, \
$\{0,17t-1,20t\}$, \
$\{0,25t,29t\}$.
\end{center}

There are $4t$ base blocks of size 4.
\begin{center}
\begin{tabular}{lll}
$\{0,20t+i+2,26t-i,26t+2i+1\}$, &$1\le i\le t-2$;\\
$\{0,15t+2i-1,18t-i-1,28t+i\}$, &$1\le i\le t-2$;\\
$\{0,15t+2i,25t-i,29t+i+1\}$,&$1\le i\le t-2$;\\
$\{0,4t-i,14t+i,24t-2i-1\}$, &$1\le i\le t-2$;\\
\end{tabular}
\end{center}

\begin{center}
\begin{tabular}{lll}
$\{0,6t-1,24t-2,28t-1\}$, &
$\{0,7t-1,24t-4,24t-1\}$,&
$\{0,7t,20t+2,26t\}$, \\
$\{0,7t+1,22t+1,29t-1\}$, &
$\{0,7t+2,26t+1,29t+1\}$,&
$\{0,10t+1,20t+1,30t\}$, \\
$\{0,12t+1,12t+2,24t\}$, &
$\{0,13t+1,25t+1,28t\}$.
\end{tabular}
\end{center}

(2)  $s=2t+1$.  For $t\in \{0,1,\dots,6\}$, all base blocks are listed in Appendix \ref{app-C}. For $t\geq7$, there are $2t+1$ base blocks of size 3.
\begin{center}
\begin{tabular}{lll}
$\{0,3t+i+4,26t-2i+9\}$, & $1 \leq i \leq t-6$;\\
$\{0,8t-i-1,23t-3i+3\}$, & $1 \leq i \leq t-6$;\\
\end{tabular}
\end{center}

\begin{center}
\begin{tabular}{lll}
$\{0,8t+7,16t+8\}$,&
$\{0,11t+3,20t+15\}$, &
$\{0,16t+4,29t+16\}$, \\
$\{0,16t+5,29t+11\}$,&
$\{0,20t+5,29t+13\}$, &
$\{0,20t+6,29t+12\}$, \\
$\{0,20t+7,29t+17\}$,&
$\{0,20t+14,24t+17\}$,&
$\{0,20t+17,20t+20\}$, \\
$\{0,24t+7,27t+8\}$,&
$\{0,24t+13,29t+15\}$, &
$\{0,26t+6,29t+10\}$, \\
$\{0,29t+8,29t+14\}$.
\end{tabular}
\end{center}

There are $4t+2$ base blocks of size 4.
\begin{center}
\begin{tabular}{lll}
$\{0,5t-i+2,11t-2i+3,23t-3i+10\}$, &$1 \leq i \leq t-2$;\\
$\{0,19t+i+6,27t+2i+13,30t-i+16\}$, &$1 \leq i \leq t-2$;\\
$\{0,12t+i+6,27t-i+7,27t+2i+8\}$,&$1 \leq i \leq t-2$;\\
$\{0,6t+i,24t-i+7,24t+2i+6\}$, &$1 \leq i \leq t-2$;\\
\end{tabular}
\end{center}

\begin{center}
\begin{tabular}{ll}
$\{0,3t+2,26t+8,29t+6\}$, &
$\{0,7t-1,23t+5,27t+7\}$,\\
$\{0,7t+1,20t+9,23t+8\}$, &
$\{0,7t+3,20t+13,27t+13\}$,\\
$\{0,8t+2,16t+1,23t+3\}$,&
$\{0,8t+5,24t+15,27t+11\}$,\\
$\{0,8t+6,16t+9,24t+9\}$, &
$\{0,13t+14,20t+18,24t+19\}$,\\
$\{0,16t+2,19t+5,27t+9\}$, &
$\{0,20t+11,20t+12,24t+11\}$.
\end{tabular}
\end{center}

The conclusion holds.
\qed\vspace{0.2cm}

\noindent {\bf \emph{Proof of Theorem} \ref{th3}}
Let $n=30s +r$ with $s\geq 0$ and $r\in\{1,3,5,7,9,11,13,15,17,19,21,23,$ $25,27,29\}$. If $r=1$, that is, $n\equiv1\pmod{30}$, then an $(n, \{3,4\}, 1, (\frac{1}{3},\frac{2}{3}))$-GDF exists by Lemma \ref{s12}. This yields a maximal $(n, \{3,4\}, 1, (\frac{1}{3},\frac{2}{3}))$-GDP with $\frac{n-1}{10}=3s$ base blocks;
 denote the collection of these base blocks by $\mathcal{F}$.
 For $r\in\{3,5,7,9\}$, $\mathrm{N}(n, \{3,4\}, 1, (\frac{1}{3},\frac{2}{3})) \leq \lfloor\frac{n-1}{10}\rfloor= 3s$, i.e.,
  a maximal $(n, \{3,4\}, 1, (\frac{1}{3},\frac{2}{3}))$-GDP has $3s$ base blocks,  and we may take $\mathcal{F}$ as its set of base blocks.
For $r\in\{11,13,15,17,19\}$, $\mathrm{N}(n, \{3,4\}, 1, (\frac{1}{3},\frac{2}{3})) \leq \lfloor\frac{n-1}{10}\rfloor= 3s+1$.
For $r\in\{21,23,25,27,29\}$,  $\mathrm{N}(n, \{3,4\}, 1, (\frac{1}{3},\frac{2}{3})) \leq \lfloor\frac{n-1}{10}\rfloor= 3s+2$.
Since the proportion constraint is $Q=(\frac{1}{3},\frac{2}{3})$, a maximal $(n, \{3,4\}, 1, (\frac{1}{3},\frac{2}{3}))$-GDP still contains $3s$ base blocks, and we may also take $\mathcal{F}$ as its set of base blocks.

Therefore, by Theorem \ref{dengjia}, the conclusion  holds.
\qed

\section{The existence of optimal $(n, \{3,4\},  1,(\frac{3}{4},\frac{1}{4}))$-GOCs}
From Equation (\ref{zong}), we have the following lemma.
\begin{lemma}\label{31}
If an $(n, \{3,4\},  1,(\frac{3}{4},\frac{1}{4}))$-{\rm GDF} exists, then $n\equiv1\pmod{30}$.
\end{lemma}

In the following, we establish the existence of an $(n, \{3,4\},  1, (\frac{3}{4},\frac{1}{4}))$-GDF via direct constructions. We divide our discussion into two cases. Let $n=30s+1$, where $s=2t+r$ with $0\leq r \leq 1$. The $(n, \{3,4\},  1,(\frac{3}{4},\frac{1}{4}))$-GDF contains $\frac{2(n-1)}{15}$ base blocks.

\begin{lemma}\label{s31}
There exists an  $(n, \{3,4\},  1,(\frac{3}{4},\frac{1}{4}))$-{\rm GDF} for any $n\equiv1\pmod{30}$, $n>1$.
\end{lemma}
{\Proof} Let $n=30s+1$.

(1)  $s=2t$. For $t=1$, all  base blocks are listed in Appendix \ref{app-D}. For $t\geq 2$, there are $6t$  base blocks of size 3.
\begin{center}
\begin{tabular}{lll}
$\{0,2i-1,13t+i\}$, & $1 \leq i \leq t-1$;\\
$\{0,6i,20t+2i-1\}$,  & $1 \leq i \leq t-1$;\\
$\{0,6i-2,27t+3i-1\}$,& $1 \leq i \leq t-1$;\\
$\{0,6i+2,16t+4i+1\}$, & $1 \leq i \leq t-1$;\\
$\{0,2t+2i-1,24t+3i-1\}$, & $1 \leq i \leq t-1$;\\
$\{0,4t+2i+1,27t+3i+1\}$, & $1 \leq i \leq t-1$.
\end{tabular}
\end{center}

\begin{center}
\begin{tabular}{lll}
$\{0,6t,24t\}$,&
$\{0,12t,24t+1\},$&
$\{0,2t-1,16t-1\}$,\\
$\{0,8t,30t\}$,&
$\{0,10t,30t-1\}$,&
$\{0,6t-2,22t-1\}$.
\end{tabular}
\end{center}

There are $2t$ base blocks of size 4.
\begin{center}
\begin{tabular}{lll}
$\{0,6t+i,14t+2i,24t+3i\}$, &$1 \leq i \leq 2t-1$.
\end{tabular}
\end{center}

\begin{center}
\begin{tabular}{llll}
$\{0,2,4t+1,27t+1\}$.
\end{tabular}
\end{center}

(2)   $s=2t+1$. For $t\in \{0,1\}$, all  base blocks are listed in Appendix \ref{app-D}. For $t \geq 2$, there are $6t+3$ base blocks of size 3.
 \begin{center}
\begin{tabular}{lll}
$\{0,6i,27t+3i+13\}$, & $1 \leq i \leq t-1 $;\\
$\{0,2i+1,13t+i+6\}$, & $1 \leq i \leq t-1 $;\\
$\{0,6i+2,20t+2i+8\}$, & $1 \leq i \leq t-1 $;\\
$\{0,6i+4,16t+4i+12\}$, & $1 \leq i \leq t-1 $;\\
$\{0,2t+2i-1,24t+3i+11\}$, & $1 \leq i \leq t-1 $;\\
$\{0,4t+2i-1,27t+3i+11\}$, & $1 \leq i \leq t-1 $.
\end{tabular}
\end{center}

 \begin{center}
\begin{tabular}{lll}
$\{0,2,30t+13\}$,&
$ \{0,4,22t+12\}$,&
$\{0,4t-1,27t+11\}$,\\
$\{0,6t-1,22t+11\}$,&
$ \{0,6t,20t+6\}$,&
$\{0,6t+1,30t+14\}$,\\
$\{0,6t+2,22t+10\}$,&
$ \{0,6t+3,30t+15\}$,&
$\{0,8t+4,18t+9\}$.\\
\end{tabular}
\end{center}

There are $2t+1$ base blocks of size 4.
\begin{center}
\begin{tabular}{lll}
$\{0,6t+i+3,14t+2i+7,24t+3i+12\}$, & $1\leq i \leq 2t$.\\
\end{tabular}
\end{center}

\begin{center}
\begin{tabular}{llll}
$\{0,13t+5,13t+6,27t+13\}$.\\
\end{tabular}
\end{center}

The conclusion holds.
\qed

\noindent {\bf \emph{Proof of Theorem} \ref{th4}}
Let $n=30s + r$ with $s\geq 0$ and $r\in\{1,3,5,7,9,11,13,15,17,19,21,23,$ $25,27,29\}$. If $r=1$, that is, $n\equiv1\pmod{30}$, then an $(n, \{3,4\}, 1, (\frac{3}{4},\frac{1}{4}))$-GDF exists by Lemma \ref{s31}. This yields a maximal $(n, \{3,4\}, 1, (\frac{3}{4},\frac{1}{4}))$-GDP with $\frac{2(n-1)}{15}=4s$ base blocks; denote the collection of these base blocks by $\mathcal{F}$.
For $r\in\{3,5,7\}$, $\mathrm{N}(n, \{3,4\}, 1, (\frac{3}{4},\frac{1}{4})) \leq \lfloor\frac{2(n-1)}{15}\rfloor=4s$, i.e.,
 a maximal $(n, \{3,4\}, 1, (\frac{3}{4},\frac{1}{4}))$-GDP has $4s$ base blocks, and we may take $\mathcal{F}$ as its set of base blocks.
For $r\in\{9,11,13,15\}$, $\mathrm{N}(n, \{3,4\}, 1, (\frac{3}{4},\frac{1}{4})) \leq \lfloor\frac{2(n-1)}{15}\rfloor =4s+1$.
For $r\in\{17,19,21,23\}$, $\mathrm{N}(n, \{3,4\}, 1, (\frac{3}{4},\frac{1}{4})) \leq \lfloor\frac{2(n-1)}{15}\rfloor =4s+2$.
For $r\in\{25,27,29\}$,  $\mathrm{N}(n, \{3,4\}, 1, (\frac{3}{4},\frac{1}{4})) \leq \lfloor\frac{2(n-1)}{15}\rfloor =4s+3$.
Since the proportion constraint is $Q=(\frac{3}{4},\frac{1}{4})$, a maximal $(n, \{3,4\}, 1, (\frac{3}{4},\frac{1}{4}))$-GDP still contains $4s$ base blocks, and we may also take $\mathcal{F}$ as its set of base blocks.

Therefore, by Theorem \ref{dengjia}, the conclusion  holds.
\qed

\section{The existence of optimal $(n, \{3,4\},  1,(\frac{1}{4},\frac{3}{4}))$-GOCs}\label{di7}
From Equation (\ref{zong}), we have the following lemma.
\begin{lemma}\label{13}
If an $(n, \{3,4\},  1,(\frac{1}{4},\frac{3}{4}))$-{\rm GDF} exists, then $n\equiv1\pmod{42}$.
\end{lemma}

In the following, we establish the existence of an $(n, \{3,4\},  1,(\frac{1}{4},\frac{3}{4}))$-GDF  via direct constructions.  The $(n, \{3,4\},  1,(\frac{1}{4},\frac{3}{4}))$-GDF contains $\frac{2(n-1)}{21}$ base blocks.

\begin{lemma}\label{s13}
There exists an  $(n, \{3,4\},  1,(\frac{1}{4},\frac{3}{4}))$-{\rm GDF} for any $n\equiv1\pmod{42}$, $n>1$.
\end{lemma}
{\Proof} Let $n=42t+1$.  For $t \in \{1,2\}$, all base blocks are listed in Appendix \ref{app-E}. For $t \geq 3$, there are $t$ base blocks of size 3.
\begin{center}
\begin{tabular}{lll}
$\{0,11t-i,17t+3i+1\}$, & $1\le i\le t-2$. & \\
\end{tabular}
\end{center}

\begin{center}
\begin{tabular}{lll}
$\{0,2,10t-3\}$, &
$\{0,6t+2,17t+3\}$.
\end{tabular}
\end{center}

There are $3t$  base blocks of size 4.
\begin{center}
\begin{tabular}{lll}
$\{0,4t+i,6t-i+1,12t+3i\}$, &$1\le i\le t-2$;\\
$\{0,6t+2i+2,17t+3i+3,21t-i+1\}$, &$1\le i\le t-2$;\\
$\{0,2t+2i+1,17t-i+2,17t+3i+2\}$, & $1\le i\le t-2$.\\
\end{tabular}
\end{center}

\begin{center}
\begin{tabular}{lll}
$\{0,4t,15t,20t+2\}$,&
$\{0,1,12t+1,20t+1\}$, &
$\{0,2t+1,12t+2,17t+2\}$, \\
$\{0,4t-2,10t-1,20t-1\}$, &
$\{0,3,4t-1,16t+3\}$, &
$\{0,5t-1,15t-3,20t-2\}$.
\end{tabular}
\end{center}

The conclusion holds.
\qed

\noindent {\bf \emph{Proof of Theorem} \ref{th5}}
Let $n=42s + r$ with $s\geq 0$ and $r\in\{1,3,5,7,9,11,13,15,17,19,21,23,$ $25,27,29,31,33,35,37,39,41\}$. If $r=1$, that is, $n\equiv1\pmod{42}$, then an $(n, \{3,4\}, 1, (\frac{1}{4},\frac{3}{4}))$-GDF exists by Lemma \ref{s13}. This yields a maximal $(n, \{3,4\}, 1, (\frac{1}{4},\frac{3}{4}))$-GDP with $\frac{2(n-1)}{21}=4s$ base blocks; denote the collection of these base blocks by $\mathcal{F}$.
For $r\in\{3,5,7,9,11\}$,  $\mathrm{N}(n, \{3,4\}, 1, (\frac{1}{4},\frac{3}{4})) \leq \lfloor\frac{2(n-1)}{21}\rfloor=4s$, i.e.,
a maximal $(n, \{3,4\}, 1, (\frac{1}{4},\frac{3}{4}))$-GDP has $4s$ base blocks, and we may take $\mathcal{F}$ as its set of base blocks.
For $r\in\{13,15,17,19,21\}$, $\mathrm{N}(n, \{3,4\}, 1, $ $(\frac{1}{4},\frac{3}{4})) \leq \lfloor\frac{2(n-1)}{21}\rfloor=4s+1$.
For $r\in\{23,25,27,29,31\}$, $\mathrm{N}(n, \{3,4\}, 1, (\frac{1}{4},\frac{3}{4})) \leq \lfloor\frac{2(n-1)}{21}\rfloor=4s+2$.
For $r\in\{33,35,37,39,41\}$, $\mathrm{N}(n, \{3,4\}, 1, (\frac{1}{4},\frac{3}{4})) \leq \lfloor\frac{2(n-1)}{21}\rfloor=4s+3$.
Since the proportion constraint is $Q=(\frac{1}{4},\frac{3}{4})$,  a maximal $(n, \{3,4\}, 1, (\frac{1}{4},\frac{3}{4}))$-GDP still contains $4s$ base blocks, and we may also take $\mathcal{F}$ as its set of base blocks.

Therefore, by Theorem \ref{dengjia}, the conclusion  holds.
\qed

\section{Concluding remarks}
Based on the equivalence between   GOCs with  weight distribution and GDPs with base block  proportion,  $(n,K,1, Q)$-GDFs were investigated in this paper. By using direct {\mbox constructions,} we determine the existence spectrum of   $(n, \{3,4\}, 1, Q)$-GDFs   for each of the five specified distributions $Q\in\bigl\{\left(\tfrac12,\tfrac12\right),\left(\tfrac23,\tfrac13\right),\left(\tfrac13,\tfrac23\right),\left(\tfrac34,\tfrac14\right),
$ $ \left(\tfrac14,\tfrac34\right)\bigr\}$.  The main results of GDFs are listed in  Table \ref{zongbiao}.
As a consequence, the  corresponding  optimal $(n,\{3,4\},1,Q)$-GOCs  are established.

Determining the existence spectrum of an $(n\times m,\{3,4\},1,Q)$-GDF and an optimal $(n\times m,\{3,4\},1,Q)$-GOC for $n,m >1$ remains  open and deserves further investigation. Another promising direction is to extend the direct constructions presented in this paper to other  weight sets $K$ with $|K|>1$ and to additional prescribed distributions $Q$.

\begin{table}[H]
\renewcommand{\arraystretch}{1.4}
\centering
\caption{The results of \((n, \{3,4\}, 1, Q)\)-GDFs}\label{zongbiao}
{\small \begin{tabular}{|c|c|c|}
\hline
  $Q$ &  $n$ & The number of base blocks \\
\hline
\((\tfrac12, \tfrac12)\) & \(n\equiv 1 \pmod{18}\) & \(\frac{n-1}{9}\) \\
\hline
\((\tfrac23, \tfrac13)\) & \(n\equiv 1 \pmod{24}\) & \(\frac{n-1}{8}\) \\
\hline
\((\tfrac13, \tfrac23)\) & \(n\equiv 1 \pmod{30}\) & \(\frac{n-1}{10}\) \\
\hline
\((\tfrac34, \tfrac14)\) & \(n\equiv 1 \pmod{30}\) & \(\frac{2(n-1)}{15}\) \\
\hline
\((\tfrac14, \tfrac34)\) & \(n\equiv 1 \pmod{42}\) & \(\frac{2(n-1)}{21}\) \\
\hline
\end{tabular}}
\end{table}

 \vskip 12pt
\noindent
\textbf{Declaration of competing interest}

The authors declare that they have no known competing financial interests.

\vskip 12pt
\noindent
\textbf{ Data availability}

No data was used for the research described in the article.

\vskip 12pt

\noindent
\textbf{Acknowledgments}

The work  was funded by Science Research Project of Hebei Education Department under Grant JCZX2026032, the Natural Science Foundation of Hebei Province under Grant A2025205023, the Project Supported by Science Foundation of Hebei Normal University under Grant  L2026ZD01.

\newpage

{\centering\title{\bf\Large{ Appendix}}}
\appendix
\section{Lemma \ref{s11}}\label{app-A}
\scriptsize
The parameters and the base blocks are listed below.\\

\noindent (1) For $t=1$, $s=6$, $n=109$. The base blocks are as follows:
\begin{center}
\begin{tabular}{lllll}
$\{0,33,34\}$,&
$\{0,43,49\}$,&
$\{0,39,47\}$,&
$\{0,20,36\}$,&
$ \{0,28,45\}$,\\
$\{0,30,51\}$,&
$ \{0,35,50,54\}$,&
$\{0,11,48,53\}$,&
$\{0,29,31,38\}$,&
$\{0,18,41,44\}$,\\
$\{0,27,40,52\}$,&
$\{0,22,32,46\}$.
\end{tabular}
\end{center}

For $t=2$, $s=12$, $n=217$. The base blocks are as follows:
\begin{center}
\begin{tabular}{lllll}
$\{0,5,92\}$, &
$\{0,1,105\}$, &
$\{0,15,73\}$, &
$\{0,11,77\}$, &
$\{0,20,102\}$,\\
$\{0,14,88\}$, &
$\{0,4,55\}$, &
$\{0,23,94\}$, &
$\{0,31,84\}$, &
$\{0,7,75\}$,\\
$\{0,12,69\}$, &
$\{0,16,96\}$, &
$\{0,2,48,91\}$, &
$\{0,34,61,106\}$, &
$\{0,3,24,86\}$, \\
$\{0,19,52,78\}$, &
$\{0,6,85,103\}$,&
$\{0,22,54,98\}$, &
$\{0,8,38,101\}$, &
$\{0,37,47,107\}$, \\
$\{0,9,49,99\}$, &
$\{0,35,64,100\}$,&
$\{0,25,42,81\}$, &
$\{0,13,41,108\}$.
\end{tabular}
\end{center}

\noindent
(2) For $t=0$, $s=1$, $n=19$. The base blocks are as follows:
\begin{center}
\begin{tabular}{lllll}
$\{0,1,8\}$,&
$\{0,3,5,9\}$.
\end{tabular}
\end{center}

For $t=1$, $s=7$, $n=127$. The base blocks are as follows:
\begin{center}
\begin{tabular}{lllll}
$\{0,6,45\}$,&
$\{0,7,44\}$,&
$\{0,9,52\}$,&
$\{0,12,53\}$,&
$ \{0,14,48\}$,\\
$\{0,24,51\}$,&
$\{0,28,57\}$,&
$ \{0,4,5,59\}$,&
$\{0,10,36,56\}$,&
$\{0,15,32,62\}$,\\
$\{0,16,18,49\}$,&
$\{0,21,40,63\}$,&
$\{0,22,35,60\}$,&
$\{0,3,11,61\}$.\\
\end{tabular}
\end{center}

For $t=2$, $s=13$, $n=235$. The base blocks are as follows:
\begin{center}
\begin{tabular}{lllll}
$\{0,5,117\}$, &
$\{0,4,36\}$, &
$\{0,7,74\}$, &
$\{0,13,108\}$, &
$\{0,15,104\}$,\\
$\{0,17,94\}$, &
$\{0,18,105\}$, &
$\{0,20,66\}$, &
$\{0,22,101\}$, &
$\{0,23,98\}$,\\
$\{0,43,91\}$, &
$\{0,44,102\}$, &
$\{0,49,100\}$, &
$\{0,1,114,116\}$, &
$\{0,3,24,86\}$, \\
$\{0,6,71,109\}$, &
$\{0,8,76,90\}$, &
$\{0,9,63,93\}$,&
$\{0,11,64,99\}$, &
$\{0,16,55,96\}$, \\
$\{0,19,50,92\}$, &
$\{0,25,81,110\}$, &
$\{0,28,40,97\}$,&
$\{0,33,59,111\}$, &
$\{0,34,61,106\}$, \\
$\{0,37,47,107\}$.
\end{tabular}
\end{center}

\noindent
(3) For $t=0$, $s=2$, $n=37$. The base blocks are as follows:
\begin{center}
\begin{tabular}{lllll}
$\{0,5,16\}$,&
$\{0,6,18\}$,&
$\{0,1,4,14\}$,&
$\{0,2,9,17\}$.
\end{tabular}
\end{center}

For $t=1$, $s=8$, $n=145$. The base blocks are as follows:
\begin{center}
\begin{tabular}{lllll}
$\{0,3,48\}$,&
$\{0,8,54\}$,&
$\{0,10,70\}$,&
$\{0,12,59\}$,&
$\{0,22,56\}$,\\
$\{0,29,72\}$,&
$\{0,13,50\}$,&
$\{0,14,65\}$,&
$\{0,7,35,68\}$,&
$\{0,15,36,67\}$,\\
$\{0,18,38,57\}$,&
$\{0,25,42,69\}$,&
$\{0,1,41,64\}$,&
$\{0,2,26,32\}$,&
$\{0,4,53,62\}$,\\
$\{0,5,16,71\}$.
\end{tabular}
\end{center}

For $t=2$, $s=14$, $n=253$. The base blocks are as follows:
\begin{center}
\begin{tabular}{lllll}
$\{0,2,120\}$,&
$\{0,9,93\}$,&
$\{0,42,109\}$,&
$\{0,43,101\}$,&
$\{0,13,103\}$,\\
$\{0,15,104\}$,&
$\{0,19,110\}$,&
$\{0,25,99\}$,&
$\{0,26,55\}$,&
$\{0,27,122\}$,\\
$\{0,36,97\}$,&
$\{0,37,94\}$,&
$\{0,49,125\}$,&
$\{0,59,121\}$,&
$\{0,7,12,126\}$,\\
$\{0,8,78,108\}$,&
$\{0,10,63,98\}$,&
$\{0,16,44,112\}$,&
$\{0,17,31,81\}$,&
$\{0,18,39,105\}$,\\
$\{0,4,86,106\}$,&
$\{0,6,60,71\}$,&
$\{0,1,47,124\}$,&
$\{0,3,83,116\}$,&
$\{0,22,56,107\}$,\\
$\{0,23,75,115\}$,&
$\{0,32,73,111\}$,&
$\{0,45,69,117\}$.
\end{tabular}
\end{center}

For $t=3$, $s=20$, $n=361$. The base blocks are as follows:
\begin{center}
\begin{tabular}{lllll}
$\{0,1,146\}$, &
$\{0,3,154\}$, &
$\{0,5,93\}$, &
$\{0,6,149\}$, &
$\{0,7,140\}$,\\
$\{0,8,102\}$, &
$\{0,9,136\}$, &
$\{0,18,155\}$, &
$\{0,20,75\}$, &
$\{0,24,90\}$,\\
$\{0,26,121\}$, &
$\{0,29,160\}$, &
$\{0,35,135\}$, &
$\{0,39,119\}$, &
$\{0,48,158\}$,\\
$\{0,56,157\}$, &
$\{0,58,170\}$, &
$\{0,59,166\}$, &
$\{0,69,150\}$, &
$\{0,71,163\}$,\\
$\{0,2,30,178\}$, &
$\{0,4,91,169\}$, &
$\{0,10,113,174\}$, &
$\{0,11,63,152\}$, &
$\{0,12,126,142\}$,\\
$\{0,13,47,172\}$, &
$\{0,14,68,118\}$, &
$\{0,17,40,139\}$, &
$\{0,25,70,153\}$, &
$\{0,27,124,161\}$,\\
$\{0,32,106,179\}$, &
$\{0,33,98,177\}$, &
$\{0,36,51,168\}$, &
$\{0,41,72,156\}$, &
$\{0,42,64,180\}$,\\
$\{0,44,82,167\}$, &
$\{0,46,67,175\}$, &
$\{0,53,96,173\}$, &
$\{0,57,76,162\}$, &
$\{0,60,109,171\}$.
\end{tabular}
\end{center}

 For $t=4$, $s=26$, $n=469$. The base blocks are as follows:
\begin{center}
\begin{tabular}{llllll}
$\{0,4,216\}$, &
$\{0,5,135\}$, &
$\{0,10,215\}$, &
$\{0,14,112\}$, &
$\{0,15,207\}$,\\
$\{0,16,220\}$, &
$\{0,17,208\}$, &
$\{0,19,165\}$, &
$\{0,24,218\}$, &
$\{0,28,201\}$,\\
$\{0,31,213\}$, &
$\{0,36,175\}$, &
$\{0,43,91\}$, &
$\{0,50,176\}$, &
$\{0,52,157\}$,\\
$\{0,53,186\}$, &
$\{0,56,160\}$, &
$\{0,57,200\}$, &
$\{0,59,225\}$, &
$\{0,63,178\}$,\\
$\{0,64,219\}$, &
$\{0,65,184\}$, &
$\{0,77,229\}$, &
$\{0,79,172\}$, &
$\{0,86,226\}$,\\
$\{0,103,227\}$,&
$\{0,1,222,224\}$, &
$\{0,3,73,202\}$, &
$\{0,7,114,188\}$, &
$\{0,8,35,198\}$, \\
$\{0,9,147,179\}$,&
$\{0,11,100,185\}$, &
$\{0,18,58,159\}$, &
$\{0,21,158,183\}$, &
$\{0,22,149,232\}$,\\
$\{0,23,94,145\}$,&
$\{0,26,46,197\}$, &
$\{0,29,128,196\}$, &
$\{0,33,117,177\}$, &
$\{0,34,142,214\}$, \\
$\{0,37,125,206\}$,&
$\{0,38,44,120\}$, &
$\{0,39,187,234\}$, &
$\{0,41,154,209\}$, &
$\{0,42,134,231\}$, \\
$\{0,61,106,217\}$,&
$\{0,62,75,193\}$, &
$\{0,66,161,230\}$, &
$\{0,67,116,203\}$, &
$\{0,78,132,228\}$, \\
$\{0,80,110,233\}$,&
$\{0,90,102,211\}$.
\end{tabular}
\end{center}

\noindent
(4) For $t=0$, $s=3$, $n=55$. The base blocks are as follows:
\begin{center}
\begin{tabular}{llllll}
$\{0,2,26\}$, &
$\{0,3,14\}$, &
$\{0,4,23\}$,&
$\{0,1,16,22\}$, &
$\{0,5,12,25\}$, &
$\{0,9,17,27\}$.
\end{tabular}
\end{center}

For $t=1$, $s=9$, $n=163$. The base blocks are as follows:
\begin{center}
\begin{tabular}{lllll}
$\{0,2,40\}$, &
$\{0,5,57\}$, &
$\{0,6,61\}$, &
$\{0,7,80\}$, &
$\{0,10,68\}$,\\
$\{0,11,65\}$, &
$\{0,13,35\}$, &
$\{0,17,81\}$, &
$\{0,21,67\}$, &
$\{0,3,36,75\}$, \\
$\{0,4,49,74\}$, &
$\{0,8,9,71\}$, &
$\{0,12,44,78\}$, &
$\{0,14,41,56\}$,&
$\{0,16,53,76\}$, \\
$\{0,18,47,77\}$, &
$\{0,19,43,69\}$, &
$\{0,28,48,79\}$.
\end{tabular}
\end{center}

For $t=2$, $s=15$, $n=271$. The base blocks are as follows:
\begin{center}
\begin{tabular}{lllll}
$\{0,1,105\}$, &
$\{0,2,120\}$, &
$\{0,3,42\}$, &
$\{0,9,93\}$, &
$\{0,14,124\}$,\\
$\{0,16,97\}$, &
$\{0,18,131\}$, &
$\{0,19,106\}$, &
$\{0,25,99\}$, &
$\{0,26,128\}$,\\
$\{0,31,134\}$, &
$\{0,37,94\}$, &
$\{0,43,101\}$, &
$\{0,48,130\}$, &
$\{0,49,125\}$,\\
$\{0,4,54,121\}$, &
$\{0,6,71,135\}$, &
$\{0,7,12,126\}$, &
$\{0,8,78,108\}$, &
$\{0,10,63,98\}$,\\
$\{0,11,80,127\}$, &
$\{0,13,28,96\}$, &
$\{0,21,66,112\}$, &
$\{0,22,56,107\}$, &
$\{0,23,75,115\}$,\\
$\{0,24,44,133\}$, &
$\{0,27,86,122\}$, &
$\{0,32,73,111\}$, &
$\{0,33,62,123\}$, &
$\{0,55,72,132\}$.
\end{tabular}
\end{center}

For $t=3$, $s=21$, $n=379$. The base blocks are as follows:
\begin{center}
\begin{tabular}{lllll}
$\{0,2,135\}$, &
$\{0,8,44\}$, &
$\{0,18,161\}$, &
$\{0,24,124\}$, &
$\{0,35,183\}$,\\
$\{0,37,169\}$, &
$\{0,45,163\}$, &
$\{0,46,182\}$, &
$\{0,53,154\}$, &
$\{0,54,180\}$,\\
$\{0,60,166\}$, &
$\{0,63,142\}$, &
$\{0,68,155\}$, &
$\{0,69,189\}$, &
$\{0,71,187\}$,\\
$\{0,80,164\}$, &
$\{0,83,185\}$, &
$\{0,86,177\}$, &
$\{0,98,131\}$, &
$\{0,107,156\}$,\\
$\{0,134,157\}$, &
$\{0,1,150,179\}$, &
$\{0,3,55,128\}$, &
$\{0,4,93,151\}$, &
$\{0,5,95,176\}$, \\
$\{0,6,48,158\}$,&
$\{0,7,112,188\}$, &
$\{0,9,34,174\}$, &
$\{0,10,109,129\}$, &
$\{0,12,97,172\}$, \\
$\{0,16,137,175\}$,&
$\{0,17,111,139\}$, &
$\{0,19,41,186\}$, &
$\{0,27,77,144\}$, &
$\{0,30,96,168\}$, \\
$\{0,32,88,162\}$,&
$\{0,40,61,153\}$, &
$\{0,43,57,184\}$, &
$\{0,47,62,170\}$, &
$\{0,59,70,173\}$, \\
$\{0,64,115,146\}$,&
$\{0,65,78,104\}$.
\end{tabular}
\end{center}

For $t=4$, $s=27$, $n=487$. The base blocks are as follows:
\begin{center}
\begin{tabular}{lllll}
$\{0,4,235\}$, &
$\{0,11,59\}$, &
$\{0,21,182\}$, &
$\{0,28,219\}$, &
$\{0,46,143\}$,\\
$\{0,47,121\}$, &
$\{0,50,222\}$, &
$\{0,52,166\}$, &
$\{0,55,195\}$, &
$\{0,56,241\}$,\\
$\{0,68,187\}$, &
$\{0,72,201\}$, &
$\{0,77,177\}$, &
$\{0,80,170\}$, &
$\{0,83,189\}$,\\
$\{0,86,190\}$, &
$\{0,91,206\}$, &
$\{0,92,208\}$, &
$\{0,95,243\}$, &
$\{0,112,240\}$,\\
$\{0,117,237\}$, &
$\{0,130,175\}$, &
$\{0,132,176\}$, &
$\{0,142,207\}$, &
$\{0,145,209\}$,\\
$\{0,179,210\}$, &
$\{0,181,211\}$, &
$\{0,1,168,204\}$, &
$\{0,3,60,229\}$, &
$\{0,5,113,183\}$, \\
$\{0,6,156,234\}$, &
$\{0,7,199,239\}$,&
$\{0,10,198,230\}$, &
$\{0,12,73,224\}$, &
$\{0,13,144,171\}$, \\
$\{0,14,147,173\}$, &
$\{0,15,24,242\}$,&
$\{0,16,157,233\}$, &
$\{0,19,155,221\}$, &
$\{0,20,102,225\}$, \\
$\{0,22,146,184\}$, &
$\{0,23,149,186\}$,&
$\{0,25,58,238\}$, &
$\{0,29,118,193\}$, &
$\{0,39,174,236\}$, \\
$\{0,49,160,214\}$, &
$\{0,63,134,215\}$,&
$\{0,79,122,216\}$, &
$\{0,84,153,194\}$, &
$\{0,85,103,138\}$, \\
$\{0,87,154,196\}$, &
$\{0,88,105,139\}$,&
$\{0,93,101,200\}$, &
$\{0,96,98,223\}$.
\end{tabular}
\end{center}

\newpage
For $t=5$, $s=33$, $n=595$. The base blocks are as follows:
\begin{center}
\begin{tabular}{lllll}
$\{0,1,248\}$, &
$\{0,11,73\}$, &
$\{0,14,74\}$, &
$\{0,15,91\}$, &
$\{0,45,205\}$,\\
$\{0,64,240\}$, &
$\{0,77,218\}$, &
$\{0,78,268\}$, &
$\{0,88,209\}$, &
$\{0,92,288\}$,\\
$\{0,95,290\}$, &
$\{0,100,250\}$, &
$\{0,101,279\}$, &
$\{0,103,236\}$, &
$\{0,106,237\}$,\\
$\{0,109,238\}$, &
$\{0,114,257\}$, &
$\{0,115,259\}$, &
$\{0,116,261\}$, &
$\{0,119,278\}$,\\
$\{0,126,296\}$, &
$\{0,127,275\}$, &
$\{0,140,286\}$, &
$\{0,142,294\}$, &
$\{0,162,219\}$,\\
$\{0,164,220\}$, &
$\{0,166,221\}$, &
$\{0,177,258\}$, &
$\{0,180,260\}$, &
$\{0,183,262\}$,\\
$\{0,224,263\}$, &
$\{0,226,264\}$, &
$\{0,228,265\}$, &
$\{0,2,276,282\}$, &
$\{0,3,254,284\}$, \\
$\{0,4,98,249\}$, &
$\{0,5,40,292\}$, &
$\{0,7,26,201\}$,&
$\{0,8,235,285\}$, &
$\{0,9,93,216\}$, \\
$\{0,10,157,253\}$, &
$\{0,12,61,267\}$, &
$\{0,13,135,225\}$,&
$\{0,16,179,213\}$, &
$\{0,17,182,215\}$, \\
$\{0,18,185,217\}$, &
$\{0,20,102,291\}$, &
$\{0,24,234,293\}$,&
$\{0,25,124,295\}$, &
$\{0,27,181,229\}$, \\
$\{0,28,184,231\}$, &
$\{0,29,187,233\}$, &
$\{0,31,200,272\}$,&
$\{0,36,149,266\}$, &
$\{0,41,161,273\}$, \\
$\{0,54,125,222\}$, &
$\{0,58,211,297\}$, &
$\{0,66,155,289\}$,&
$\{0,68,186,256\}$, &
$\{0,69,208,283\}$, \\
$\{0,104,191,242\}$, &
$\{0,105,128,172\}$, &
$\{0,107,192,244\}$,&
$\{0,108,130,173\}$, &
$\{0,110,193,246\}$, \\
$\{0,111,132,174\}$.
\end{tabular}
\end{center}

For $t=6$, $s=39$, $n=703$. The base blocks are as follows:
\begin{center}
\begin{tabular}{lllll}
$\{0,14,88\}$, &
$\{0,17,89\}$, &
$\{0,48,281\}$, &
$\{0,49,299\}$, &
$\{0,60,288\}$,\\
$\{0,65,211\}$, &
$\{0,70,326\}$, &
$\{0,73,260\}$, &
$\{0,78,200\}$, &
$\{0,82,168\}$,\\
$\{0,83,226\}$, &
$\{0,84,251\}$, &
$\{0,92,254\}$, &
$\{0,106,227\}$, &
$\{0,109,270\}$,\\
$\{0,111,258\}$, &
$\{0,113,282\}$, &
$\{0,123,283\}$, &
$\{0,126,284\}$, &
$\{0,129,285\}$,\\
$\{0,132,286\}$, &
$\{0,136,306\}$, &
$\{0,137,308\}$, &
$\{0,138,310\}$, &
$\{0,139,312\}$,\\
$\{0,140,314\}$, &
$\{0,145,325\}$, &
$\{0,150,302\}$, &
$\{0,194,263\}$, &
$\{0,196,264\}$,\\
$\{0,198,265\}$, &
$\{0,212,309\}$, &
$\{0,215,311\}$, &
$\{0,218,313\}$, &
$\{0,221,315\}$,\\
$\{0,269,316\}$, &
$\{0,271,317\}$, &
$\{0,273,318\}$, &
$\{0,275,319\}$, &
$\{0,1,329,331\}$, \\
$\{0,3,337,349\}$, &
$\{0,4,340,348\}$, &
$\{0,5,338,347\}$, &
$\{0,6,341,351\}$,&
$\{0,7,339,350\}$, \\
$\{0,13,189,304\}$, &
$\{0,15,268,322\}$, &
$\{0,16,191,293\}$, &
$\{0,18,267,297\}$,&
$\{0,19,214,255\}$, \\
$\{0,20,217,257\}$, &
$\{0,21,220,259\}$, &
$\{0,22,223,261\}$, &
$\{0,23,202,321\}$,&
$\{0,24,100,248\}$, \\
$\{0,29,178,295\}$, &
$\{0,31,182,272\}$, &
$\{0,32,216,274\}$, &
$\{0,33,219,276\}$,&
$\{0,34,222,278\}$, \\
$\{0,35,225,280\}$, &
$\{0,37,141,324\}$, &
$\{0,42,177,289\}$, &
$\{0,43,246,305\}$,&
$\{0,66,210,301\}$, \\
$\{0,71,181,323\}$, &
$\{0,80,116,320\}$, &
$\{0,93,213,327\}$, &
$\{0,98,185,303\}$,&
$\{0,107,192,300\}$, \\
$\{0,124,229,290\}$, &
$\{0,125,153,206\}$, &
$\{0,127,230,292\}$, &
$\{0,128,155,207\}$,&
$\{0,130,231,294\}$, \\
$\{0,131,157,208\}$, &
$\{0,133,232,296\}$, &
$\{0,134,159,209\}$.
\end{tabular}
\end{center}

\noindent
(5) For $t=0$, $s=4$, $n=73$. The base blocks are as follows:
\scriptsize\begin{center}
\begin{tabular}{lllll}
$\{0,4,36\}$, &
$\{0,7,31\}$, &
$\{0,11,23\}$, &
$\{0,14,30\}$, &
$\{0,1,10,27\}$,\\
$\{0,2,20,35\}$, &
$\{0,3,22,28\}$, &
$\{0,5,13,34\}$.
\end{tabular}
\end{center}

For $t=1$, $s=10$, $n=181$. The base blocks are as follows:
\scriptsize\begin{center}
\begin{tabular}{lllll}
$\{0,2,86\}$, &
$\{0,4,85\}$, &
$\{0,6,61\}$, &
$\{0,9,71\}$, &
$\{0,10,33\}$,\\
$\{0,25,79\}$, &
$\{0,28,78\}$, &
$\{0,30,87\}$, &
$\{0,35,76\}$, &
$\{0,40,89\}$,\\
$\{0,1,44,70\}$, &
$\{0,3,66,77\}$, &
$\{0,7,45,67\}$, &
$\{0,8,56,80\}$, &
$\{0,13,18,47\}$,\\
$\{0,14,65,82\}$, &
$\{0,15,42,88\}$, &
$\{0,16,36,75\}$, &
$\{0,19,31,83\}$, &
$\{0,32,53,90\}$.
\end{tabular}
\end{center}

For $t=2$, $s=16$, $n=289$. The base blocks are as follows:
\scriptsize\begin{center}
\begin{tabular}{lllll}
$\{0,3,97\}$, &
$\{0,7,109\}$, &
$\{0,10,99\}$, &
$\{0,14,127\}$, &
$\{0,25,116\}$,\\
$\{0,31,105\}$, &
$\{0,35,119\}$, &
$\{0,38,131\}$, &
$\{0,40,135\}$, &
$\{0,41,124\}$,\\
$\{0,43,108\}$, &
$\{0,46,136\}$, &
$\{0,49,128\}$, &
$\{0,50,101\}$, &
$\{0,52,110\}$,\\
$\{0,60,140\}$, &
$\{0,1,123,139\}$, &
$\{0,2,30,72\}$, &
$\{0,4,22,134\}$, &
$\{0,5,69,125\}$,\\
$\{0,6,54,98\}$, &
$\{0,8,67,86\}$, &
$\{0,9,26,141\}$, &
$\{0,11,114,137\}$, &
$\{0,12,75,88\}$,\\
$\{0,15,96,133\}$, &
$\{0,20,73,107\}$, &
$\{0,21,106,142\}$, &
$\{0,27,82,144\}$, &
$\{0,29,68,129\}$,\\
$\{0,32,77,143\}$, &
$\{0,33,57,104\}$.
\end{tabular}
\end{center}

For $t=3$, $s=22$, $n=397$. The base blocks are as follows:
\scriptsize\begin{center}
\begin{tabular}{lllll}
$\{0,4,163\}$, &
$\{0,8,169\}$, &
$\{0,11,162\}$, &
$\{0,12,185\}$, &
$\{0,13,149\}$,\\
$\{0,20,128\}$, &
$\{0,23,164\}$, &
$\{0,24,122\}$, &
$\{0,25,190\}$, &
$\{0,27,144\}$,\\
$\{0,34,130\}$, &
$\{0,35,147\}$, &
$\{0,40,180\}$, &
$\{0,43,156\}$, &
$\{0,44,170\}$,\\
$\{0,49,120\}$, &
$\{0,57,166\}$, &
$\{0,63,127\}$, &
$\{0,65,153\}$, &
$\{0,72,191\}$,\\
$\{0,81,188\}$, &
$\{0,82,182\}$, &
$\{0,1,103,125\}$, &
$\{0,2,99,150\}$, &
$\{0,3,137,155\}$,\\
$\{0,5,176,192\}$, &
$\{0,6,48,95\}$, &
$\{0,9,94,181\}$, &
$\{0,10,29,196\}$, &
$\{0,15,53,198\}$,\\
$\{0,17,77,195\}$, &
$\{0,21,105,131\}$, &
$\{0,28,90,142\}$, &
$\{0,30,76,168\}$, &
$\{0,31,45,177\}$,\\
$\{0,36,115,193\}$, &
$\{0,37,158,197\}$, &
$\{0,41,111,184\}$, &
$\{0,50,104,179\}$, &
$\{0,55,135,194\}$,\\
$\{0,56,123,189\}$, &
$\{0,58,91,174\}$, &
$\{0,61,68,154\}$, &
$\{0,69,101,175\}$.
\end{tabular}
\end{center}

For $t=4$, $s=28$, $n=505$. The base blocks are as follows:
\scriptsize\begin{center}
\begin{tabular}{lllll}
$\{0,2,249\}$, &
$\{0,11,59\}$, &
$\{0,16,235\}$, &
$\{0,24,167\}$, &
$\{0,33,193\}$,\\
$\{0,49,240\}$, &
$\{0,50,222\}$, &
$\{0,52,251\}$, &
$\{0,55,237\}$, &
$\{0,56,241\}$,\\
$\{0,68,187\}$, &
$\{0,77,218\}$, &
$\{0,78,248\}$, &
$\{0,80,244\}$, &
$\{0,83,189\}$,\\
$\{0,86,190\}$, &
$\{0,90,201\}$, &
$\{0,91,206\}$, &
$\{0,92,208\}$, &
$\{0,94,242\}$,\\
$\{0,95,192\}$, &
$\{0,118,238\}$, &
$\{0,130,175\}$, &
$\{0,132,176\}$, &
$\{0,142,207\}$,\\
$\{0,145,209\}$, &
$\{0,179,210\}$, &
$\{0,181,211\}$, &
$\{0,3,60,229\}$, &
$\{0,4,100,250\}$,\\
$\{0,5,113,183\}$, &
$\{0,6,7,234\}$, &
$\{0,9,166,213\}$, &
$\{0,10,198,230\}$, &
$\{0,12,73,224\}$,\\
$\{0,13,144,171\}$, &
$\{0,14,147,173\}$, &
$\{0,19,155,221\}$, &
$\{0,20,102,225\}$, &
$\{0,21,216,252\}$,\\
$\{0,22,146,184\}$, &
$\{0,23,149,186\}$, &
$\{0,25,165,239\}$, &
$\{0,28,117,245\}$, &
$\{0,29,156,232\}$,\\
$\{0,39,174,236\}$, &
$\{0,43,58,180\}$, &
$\{0,46,125,223\}$, &
$\{0,63,134,215\}$, &
$\{0,72,112,233\}$,\\
$\{0,75,129,243\}$, &
$\{0,84,153,194\}$, &
$\{0,85,103,138\}$, &
$\{0,87,154,196\}$, &
$\{0,88,105,139\}$,\\
$\{0,93,101,200\}$.
\end{tabular}
\end{center}

For $t=5$, $s=34$, $n=613$. The base blocks are as follows:
\scriptsize\begin{center}
\begin{tabular}{lllll}
$\{0,6,255\}$, &
$\{0,7,279\}$, &
$\{0,11,73\}$, &
$\{0,14,74\}$, &
$\{0,20,287\}$,\\
$\{0,35,301\}$, &
$\{0,40,240\}$, &
$\{0,54,232\}$, &
$\{0,59,282\}$, &
$\{0,61,153\}$,\\
$\{0,66,291\}$, &
$\{0,76,201\}$, &
$\{0,99,288\}$, &
$\{0,101,250\}$, &
$\{0,102,292\}$,\\
$\{0,103,236\}$, &
$\{0,106,237\}$, &
$\{0,109,238\}$, &
$\{0,113,274\}$, &
$\{0,114,257\}$,\\
$\{0,115,259\}$, &
$\{0,116,261\}$, &
$\{0,117,268\}$, &
$\{0,140,286\}$, &
$\{0,148,298\}$,\\
$\{0,162,219\}$, &
$\{0,164,220\}$, &
$\{0,166,221\}$, &
$\{0,177,258\}$, &
$\{0,180,260\}$,\\
$\{0,183,262\}$, &
$\{0,224,263\}$, &
$\{0,226,264\}$, &
$\{0,228,265\}$, &
$\{0,1,91,303\}$,\\
$\{0,2,241,299\}$, &
$\{0,3,254,284\}$, &
$\{0,4,273,304\}$, &
$\{0,5,252,276\}$, &
$\{0,8,235,285\}$,\\
$\{0,9,93,216\}$, &
$\{0,10,157,253\}$, &
$\{0,12,206,306\}$, &
$\{0,13,95,222\}$, &
$\{0,15,170,290\}$,\\
$\{0,16,179,213\}$, &
$\{0,17,182,215\}$, &
$\{0,18,185,217\}$, &
$\{0,19,195,289\}$, &
$\{0,25,230,305\}$,\\
$\{0,26,112,234\}$, &
$\{0,27,181,229\}$, &
$\{0,28,184,231\}$, &
$\{0,29,187,233\}$, &
$\{0,41,139,210\}$,\\
$\{0,45,134,293\}$, &
$\{0,49,168,245\}$, &
$\{0,64,152,278\}$, &
$\{0,68,186,256\}$, &
$\{0,72,141,283\}$,\\
$\{0,78,175,296\}$, &
$\{0,104,191,242\}$, &
$\{0,105,128,172\}$, &
$\{0,107,192,244\}$, &
$\{0,108,130,173\}$,\\
$\{0,110,193,246\}$, &
$\{0,111,132,174\}$, &
$\{0,124,160,295\}$.
\end{tabular}
\end{center}

For $t=6$, $s=40$, $n=721$. The base blocks are as follows:
\scriptsize\begin{center}
\begin{tabular}{lllll}
$\{0,15,117\}$, &
$\{0,23,169\}$, &
$\{0,30,282\}$, &
$\{0,37,264\}$, &
$\{0,42,151\}$,\\
$\{0,49,196\}$, &
$\{0,54,321\}$, &
$\{0,66,270\}$, &
$\{0,69,258\}$, &
$\{0,72,298\}$,\\
$\{0,73,306\}$, &
$\{0,74,351\}$, &
$\{0,82,295\}$, &
$\{0,84,246\}$, &
$\{0,85,253\}$,\\
$\{0,89,323\}$, &
$\{0,92,339\}$, &
$\{0,104,325\}$, &
$\{0,108,359\}$, &
$\{0,115,291\}$,\\
$\{0,120,297\}$, &
$\{0,122,324\}$, &
$\{0,123,283\}$, &
$\{0,126,284\}$, &
$\{0,129,285\}$,\\
$\{0,132,286\}$, &
$\{0,135,279\}$, &
$\{0,136,315\}$, &
$\{0,137,308\}$, &
$\{0,138,310\}$,\\
$\{0,139,312\}$, &
$\{0,140,314\}$, &
$\{0,149,299\}$, &
$\{0,198,265\}$, &
$\{0,212,309\}$,\\
$\{0,215,311\}$, &
$\{0,218,313\}$, &
$\{0,269,316\}$, &
$\{0,271,317\}$, &
$\{0,273,318\}$,\\
$\{0,1,347,358\}$, &
$\{0,2,334,337\}$, &
$\{0,4,352,360\}$, &
$\{0,5,338,354\}$, &
$\{0,6,167,281\}$,\\
$\{0,7,307,336\}$, &
$\{0,9,340,350\}$, &
$\{0,12,342,355\}$, &
$\{0,14,205,303\}$, &
$\{0,17,192,305\}$,\\
$\{0,18,228,272\}$, &
$\{0,19,214,255\}$, &
$\{0,20,217,257\}$, &
$\{0,21,220,259\}$, &
$\{0,22,223,261\}$,\\
$\{0,24,100,287\}$, &
$\{0,31,293,353\}$, &
$\{0,32,216,274\}$, &
$\{0,33,219,276\}$, &
$\{0,34,222,278\}$,\\
$\{0,35,225,280\}$, &
$\{0,43,224,345\}$, &
$\{0,65,152,268\}$, &
$\{0,68,180,328\}$, &
$\{0,70,240,320\}$,\\
$\{0,71,119,319\}$, &
$\{0,78,256,344\}$, &
$\{0,86,145,327\}$, &
$\{0,90,183,301\}$, &
$\{0,91,185,326\}$,\\
$\{0,106,142,249\}$, &
$\{0,110,193,304\}$, &
$\{0,124,229,290\}$, &
$\{0,125,153,206\}$, &
$\{0,127,230,292\}$,\\
$\{0,128,155,207\}$, &
$\{0,130,231,294\}$, &
$\{0,131,157,208\}$, &
$\{0,133,232,296\}$, &
$\{0,134,159,209\}$.
\end{tabular}
\end{center}

For $t=7$, $s=46$, $n=829$. The base blocks are as follows:
\scriptsize\begin{center}
\begin{tabular}{lllll}
$\{0,20,356\}$, &
$\{0,35,329\}$, &
$\{0,36,132\}$, &
$\{0,43,308\}$, &
$\{0,49,176\}$,\\
$\{0,63,375\}$, &
$\{0,77,315\}$, &
$\{0,81,300\}$, &
$\{0,84,348\}$, &
$\{0,85,357\}$,\\
$\{0,86,379\}$, &
$\{0,88,259\}$, &
$\{0,98,287\}$, &
$\{0,99,295\}$, &
$\{0,104,377\}$,\\
$\{0,114,353\}$, &
$\{0,116,337\}$, &
$\{0,131,304\}$, &
$\{0,133,328\}$, &
$\{0,135,341\}$,\\
$\{0,140,347\}$, &
$\{0,141,352\}$, &
$\{0,142,378\}$, &
$\{0,143,330\}$, &
$\{0,146,331\}$,\\
$\{0,149,332\}$, &
$\{0,152,333\}$, &
$\{0,155,334\}$, &
$\{0,158,326\}$, &
$\{0,159,368\}$,\\
$\{0,160,359\}$, &
$\{0,161,361\}$, &
$\{0,162,363\}$, &
$\{0,163,365\}$, &
$\{0,164,367\}$,\\
$\{0,174,349\}$, &
$\{0,230,309\}$, &
$\{0,232,310\}$, &
$\{0,247,360\}$, &
$\{0,250,362\}$,\\
$\{0,253,364\}$, &
$\{0,256,366\}$, &
$\{0,314,369\}$, &
$\{0,316,370\}$, &
$\{0,318,371\}$,\\
$\{0,320,372\}$,&
$\{0,1,401,412\}$, &
$\{0,2,388,391\}$, &
$\{0,4,406,414\}$, &
$\{0,5,392,408\}$, \\
$\{0,6,399,413\}$,&
$\{0,7,390,405\}$, &
$\{0,9,394,404\}$, &
$\{0,12,396,409\}$, &
$\{0,17,205,339\}$,\\
$\{0,18,306,376\}$,&
$\{0,19,223,343\}$, &
$\{0,21,266,317\}$, &
$\{0,22,249,297\}$, &
$\{0,23,252,299\}$, \\
$\{0,24,255,301\}$,&
$\{0,25,258,303\}$, &
$\{0,26,261,305\}$, &
$\{0,27,197,289\}$, &
$\{0,28,118,335\}$, \\
$\{0,34,137,345\}$,&
$\{0,37,251,319\}$, &
$\{0,38,254,321\}$, &
$\{0,39,257,323\}$, &
$\{0,40,260,325\}$, \\
$\{0,41,263,327\}$,&
$\{0,57,107,355\}$, &
$\{0,76,177,313\}$, &
$\{0,80,210,382\}$, &
$\{0,82,280,374\}$, \\
$\{0,83,139,373\}$,&
$\{0,100,169,381\}$, &
$\{0,105,213,351\}$, &
$\{0,106,215,380\}$, &
$\{0,122,224,350\}$,\\
$\{0,124,166,291\}$,&
$\{0,128,225,354\}$, &
$\{0,144,267,338\}$, &
$\{0,145,178,240\}$, &
$\{0,147,268,340\}$, \\
$\{0,148,180,241\}$,&
$\{0,150,269,342\}$, &
$\{0,151,182,242\}$, &
$\{0,153,270,344\}$, &
$\{0,154,184,243\}$, \\
$\{0,156,271,346\}$,&
$\{0,157,186,244\}$.
\end{tabular}
\end{center}

\noindent
(6) For $t=0$, $s=5$, $n=91$. The base blocks are as follows:
\begin{center}
\begin{tabular}{lllll}
$\{0,3,10\}$, &
$\{0,11,44\}$, &
$\{0,12,34\}$, &
$\{0,16,43\}$, &
$\{0,17,41\}$,\\
$\{0,1,20,29\}$, &
$\{0,2,23,37\}$, &
$\{0,4,36,42\}$, &
$\{0,5,30,45\}$, &
$\{0,8,26,39\}$.
\end{tabular}
\end{center}

For $t=1$, $s=11$, $n=199$. The base blocks are as follows:
\begin{center}
\begin{tabular}{lllll}
$\{0,1,3\}$, &
$\{0,7,92\}$, &
$\{0,8,73\}$, &
$\{0,9,86\}$, &
$\{0,10,90\}$,\\
$\{0,12,82\}$, &
$\{0,16,78\}$, &
$\{0,17,69\}$, &
$\{0,26,94\}$, &
$\{0,29,76\}$,\\
$\{0,31,79\}$, &
$\{0,6,72,87\}$, &
$\{0,11,75,99\}$, &
$\{0,13,18,58\}$, &
$\{0,14,57,98\}$,\\
$\{0,19,44,93\}$, &
$\{0,20,53,91\}$, &
$\{0,22,59,89\}$, &
$\{0,28,51,83\}$, &
$\{0,34,61,97\}$,\\
$\{0,35,56,95\}$, &
$\{0,42,46,96\}$.
\end{tabular}
\end{center}

For $t=2$, $s=17$, $n=307$. The base blocks are as follows:
\begin{center}
\begin{tabular}{lllll}
$\{0,1,134\}$, &
$\{0,3,80\}$, &
$\{0,15,141\}$, &
$\{0,16,92\}$, &
$\{0,18,136\}$,\\
$\{0,20,129\}$, &
$\{0,30,88\}$, &
$\{0,36,125\}$, &
$\{0,38,151\}$, &
$\{0,42,101\}$,\\
$\{0,43,142\}$, &
$\{0,44,140\}$, &
$\{0,48,100\}$, &
$\{0,60,139\}$, &
$\{0,62,149\}$,\\
$\{0,69,147\}$, &
$\{0,72,146\}$, &
$\{0,4,25,120\}$, &
$\{0,5,90,119\}$, &
$\{0,7,124,152\}$,\\
$\{0,8,111,130\}$, &
$\{0,9,93,132\}$, &
$\{0,10,66,137\}$, &
$\{0,11,57,121\}$, &
$\{0,17,54,148\}$,\\
$\{0,22,63,128\}$, &
$\{0,24,47,97\}$, &
$\{0,26,107,138\}$, &
$\{0,27,33,135\}$, &
$\{0,32,34,83\}$,\\
$\{0,35,105,150\}$, &
$\{0,40,53,144\}$, &
$\{0,55,67,153\}$, &
$\{0,61,75,143\}$.
\end{tabular}
\end{center}

For $t=3$, $s=23$, $n=415$. The base blocks are as follows:
\begin{center}
\begin{tabular}{lllll}
$\{0,6,110\}$, &
$\{0,8,152\}$, &
$\{0,17,166\}$, &
$\{0,20,185\}$, &
$\{0,22,177\}$,\\
$\{0,31,150\}$, &
$\{0,33,141\}$, &
$\{0,35,169\}$, &
$\{0,37,157\}$, &
$\{0,39,184\}$,\\
$\{0,42,131\}$, &
$\{0,47,170\}$, &
$\{0,52,159\}$, &
$\{0,53,207\}$, &
$\{0,56,192\}$,\\
$\{0,58,197\}$, &
$\{0,64,189\}$, &
$\{0,65,168\}$, &
$\{0,71,171\}$, &
$\{0,73,203\}$,\\
$\{0,78,194\}$, &
$\{0,84,199\}$, &
$\{0,87,200\}$, &
$\{0,1,133,162\}$, &
$\{0,2,30,76\}$,\\
$\{0,3,178,193\}$, &
$\{0,4,187,205\}$, &
$\{0,5,68,158\}$, &
$\{0,7,82,180\}$, &
$\{0,10,70,196\}$,\\
$\{0,12,23,106\}$, &
$\{0,13,109,204\}$, &
$\{0,14,48,188\}$, &
$\{0,16,128,172\}$, &
$\{0,19,118,195\}$,\\
$\{0,21,122,167\}$, &
$\{0,24,79,151\}$, &
$\{0,25,91,160\}$, &
$\{0,26,111,143\}$, &
$\{0,40,102,182\}$,\\
$\{0,41,50,179\}$, &
$\{0,43,92,206\}$, &
$\{0,51,137,198\}$, &
$\{0,54,81,202\}$, &
$\{0,57,93,181\}$,\\
$\{0,59,97,164\}$.
\end{tabular}
\end{center}

For $t=4$, $s=29$, $n=523$. The base blocks are as follows:
\begin{center}
\begin{tabular}{lllll}
$\{0,11,59\}$, &
$\{0,24,224\}$, &
$\{0,29,259\}$, &
$\{0,32,161\}$, &
$\{0,46,212\}$,\\
$\{0,52,180\}$, &
$\{0,54,167\}$, &
$\{0,57,164\}$, &
$\{0,68,245\}$, &
$\{0,71,219\}$,\\
$\{0,72,197\}$, &
$\{0,73,241\}$, &
$\{0,75,247\}$, &
$\{0,77,232\}$, &
$\{0,81,201\}$,\\
$\{0,83,189\}$, &
$\{0,86,190\}$, &
$\{0,91,206\}$, &
$\{0,92,208\}$, &
$\{0,95,218\}$,\\
$\{0,96,204\}$, &
$\{0,101,235\}$, &
$\{0,102,229\}$, &
$\{0,130,175\}$, &
$\{0,132,176\}$,\\
$\{0,142,207\}$, &
$\{0,145,209\}$, &
$\{0,179,210\}$, &
$\{0,181,211\}$, &
$\{0,1,136,257\}$,\\
$\{0,2,205,254\}$, &
$\{0,3,195,231\}$, &
$\{0,4,237,253\}$, &
$\{0,5,220,227\}$, &
$\{0,9,152,234\}$,\\
$\{0,10,151,248\}$, &
$\{0,12,112,226\}$, &
$\{0,13,144,171\}$, &
$\{0,14,147,173\}$, &
$\{0,19,40,242\}$,\\
$\{0,22,146,184\}$, &
$\{0,23,149,186\}$, &
$\{0,25,33,246\}$, &
$\{0,39,137,255\}$, &
$\{0,43,199,260\}$,\\
$\{0,50,56,243\}$, &
$\{0,55,174,240\}$, &
$\{0,58,157,236\}$, &
$\{0,60,140,251\}$, &
$\{0,62,90,250\}$,\\
$\{0,63,78,261\}$, &
$\{0,70,117,239\}$, &
$\{0,74,94,244\}$, &
$\{0,76,165,258\}$, &
$\{0,84,153,194\}$,\\
$\{0,85,103,138\}$, &
$\{0,87,154,196\}$, &
$\{0,88,105,139\}$.
\end{tabular}
\end{center}

For $t=5$, $s=35$, $n=631$. The base blocks are as follows:
\begin{center}
\begin{tabular}{lllll}
$\{0,11,73\}$, &
$\{0,14,74\}$, &
$\{0,49,281\}$, &
$\{0,58,298\}$, &
$\{0,61,286\}$,\\
$\{0,72,273\}$, &
$\{0,77,289\}$, &
$\{0,82,270\}$, &
$\{0,88,282\}$, &
$\{0,90,296\}$,\\
$\{0,98,222\}$, &
$\{0,102,307\}$, &
$\{0,103,236\}$, &
$\{0,106,237\}$, &
$\{0,109,238\}$,\\
$\{0,112,283\}$, &
$\{0,113,234\}$, &
$\{0,114,257\}$, &
$\{0,115,259\}$, &
$\{0,116,261\}$,\\
$\{0,117,295\}$, &
$\{0,119,271\}$, &
$\{0,120,288\}$, &
$\{0,134,310\}$, &
$\{0,141,302\}$,\\
$\{0,146,305\}$, &
$\{0,162,219\}$, &
$\{0,164,220\}$, &
$\{0,166,221\}$, &
$\{0,177,258\}$,\\
$\{0,180,260\}$, &
$\{0,183,262\}$, &
$\{0,224,263\}$, &
$\{0,226,264\}$, &
$\{0,228,265\}$,\\
$\{0,1,149,275\}$, &
$\{0,2,94,269\}$, &
$\{0,3,214,311\}$, &
$\{0,4,256,280\}$, &
$\{0,5,71,306\}$,\\
$\{0,8,255,300\}$, &
$\{0,9,93,216\}$, &
$\{0,10,157,253\}$, &
$\{0,12,266,297\}$, &
$\{0,13,208,303\}$,\\
$\{0,15,50,299\}$, &
$\{0,16,179,213\}$, &
$\{0,17,182,215\}$, &
$\{0,18,185,217\}$, &
$\{0,19,287,312\}$,\\
$\{0,26,153,304\}$, &
$\{0,27,181,229\}$, &
$\{0,28,184,231\}$, &
$\{0,29,187,233\}$, &
$\{0,30,170,248\}$,\\
$\{0,36,135,277\}$, &
$\{0,40,200,291\}$, &
$\{0,41,227,313\}$, &
$\{0,54,122,223\}$, &
$\{0,59,209,309\}$,\\
$\{0,64,139,294\}$, &
$\{0,69,89,279\}$, &
$\{0,70,76,315\}$, &
$\{0,104,191,242\}$, &
$\{0,105,128,172\}$,\\
$\{0,107,192,244\}$, &
$\{0,108,130,173\}$, &
$\{0,110,193,246\}$, &
$\{0,111,132,174\}$, &
$\{0,118,125,314\}$.
\end{tabular}
\end{center}

For $t=6$, $s=41$, $n=739$. The base blocks are as follows:
\begin{center}
\begin{tabular}{lllll}
$\{0,14,88\}$, &
$\{0,17,89\}$, &
$\{0,48,320\}$, &
$\{0,49,352\}$, &
$\{0,60,327\}$,\\
$\{0,73,326\}$, &
$\{0,76,344\}$, &
$\{0,84,354\}$, &
$\{0,85,364\}$, &
$\{0,86,203\}$,\\
$\{0,98,332\}$, &
$\{0,107,248\}$, &
$\{0,110,361\}$, &
$\{0,114,289\}$, &
$\{0,116,343\}$,\\
$\{0,121,325\}$, &
$\{0,122,335\}$, &
$\{0,123,283\}$, &
$\{0,126,284\}$, &
$\{0,129,285\}$,\\
$\{0,132,286\}$, &
$\{0,135,363\}$, &
$\{0,137,308\}$, &
$\{0,138,310\}$, &
$\{0,139,312\}$,\\
$\{0,140,314\}$, &
$\{0,147,349\}$, &
$\{0,152,357\}$, &
$\{0,167,345\}$, &
$\{0,169,350\}$,\\
$\{0,194,263\}$, &
$\{0,196,264\}$, &
$\{0,198,265\}$, &
$\{0,212,309\}$, &
$\{0,215,311\}$,\\
$\{0,218,313\}$, &
$\{0,221,315\}$, &
$\{0,269,316\}$, &
$\{0,271,317\}$, &
$\{0,273,318\}$,\\
$\{0,275,319\}$, &
$\{0,1,4,301\}$, &
$\{0,2,145,355\}$, &
$\{0,5,182,282\}$, &
$\{0,7,340,369\}$,\\
$\{0,8,31,338\}$, &
$\{0,10,298,334\}$, &
$\{0,11,258,367\}$, &
$\{0,13,189,304\}$, &
$\{0,15,281,346\}$,\\
$\{0,16,249,339\}$, &
$\{0,18,211,359\}$, &
$\{0,19,214,255\}$, &
$\{0,20,217,257\}$, &
$\{0,21,220,259\}$,\\
$\{0,22,223,261\}$, &
$\{0,30,112,366\}$, &
$\{0,32,216,274\}$, &
$\{0,33,219,276\}$, &
$\{0,34,222,278\}$,\\
$\{0,35,225,280\}$, &
$\{0,37,150,342\}$, &
$\{0,42,161,348\}$, &
$\{0,43,295,365\}$, &
$\{0,54,162,347\}$,\\
$\{0,59,71,358\}$, &
$\{0,78,102,302\}$, &
$\{0,83,149,329\}$, &
$\{0,87,93,328\}$, &
$\{0,91,183,351\}$,\\
$\{0,104,240,360\}$, &
$\{0,106,250,368\}$, &
$\{0,111,191,337\}$, &
$\{0,124,229,290\}$, &
$\{0,125,153,206\}$,\\
$\{0,127,230,292\}$, &
$\{0,128,155,207\}$, &
$\{0,130,231,294\}$, &
$\{0,131,157,208\}$, &
$\{0,133,232,296\}$,\\
$\{0,134,159,209\}$, &
$\{0,142,151,321\}$.
\end{tabular}
\end{center}

For $t=7$, $s=47$, $n=847$. The base blocks are as follows:
\begin{center}
\begin{tabular}{lllll}
$\{0,2,401\}$, &
$\{0,11,421\}$, &
$\{0,13,335\}$, &
$\{0,16,98\}$, &
$\{0,20,259\}$,\\
$\{0,63,375\}$, &
$\{0,81,420\}$, &
$\{0,84,348\}$, &
$\{0,85,409\}$, &
$\{0,90,313\}$,\\
$\{0,99,386\}$, &
$\{0,101,215\}$, &
$\{0,103,328\}$, &
$\{0,104,377\}$, &
$\{0,109,417\}$,\\
$\{0,116,337\}$, &
$\{0,124,415\}$, &
$\{0,127,300\}$, &
$\{0,133,413\}$, &
$\{0,134,423\}$,\\
$\{0,135,341\}$, &
$\{0,136,294\}$, &
$\{0,139,304\}$, &
$\{0,141,352\}$, &
$\{0,143,330\}$,\\
$\{0,146,331\}$, &
$\{0,149,332\}$, &
$\{0,152,333\}$, &
$\{0,155,334\}$, &
$\{0,160,359\}$,\\
$\{0,161,361\}$, &
$\{0,162,363\}$, &
$\{0,163,365\}$, &
$\{0,164,367\}$, &
$\{0,174,412\}$,\\
$\{0,188,414\}$, &
$\{0,197,405\}$, &
$\{0,230,309\}$, &
$\{0,232,310\}$, &
$\{0,247,360\}$,\\
$\{0,250,362\}$, &
$\{0,253,364\}$, &
$\{0,256,366\}$, &
$\{0,314,369\}$, &
$\{0,316,370\}$,\\
$\{0,318,371\}$, &
$\{0,320,372\}$, &
$\{0,1,355,397\}$, &
$\{0,3,329,356\}$, &
$\{0,4,387,402\}$,\\
$\{0,5,209,416\}$, &
$\{0,6,298,384\}$, &
$\{0,8,388,400\}$, &
$\{0,9,394,404\}$, &
$\{0,14,357,407\}$,\\
$\{0,17,176,307\}$, &
$\{0,18,306,376\}$, &
$\{0,19,189,408\}$, &
$\{0,21,266,317\}$, &
$\{0,22,249,297\}$,\\
$\{0,23,252,299\}$, &
$\{0,24,255,301\}$, &
$\{0,25,258,303\}$, &
$\{0,26,261,305\}$, &
$\{0,28,293,418\}$,\\
$\{0,37,251,319\}$, &
$\{0,38,254,321\}$, &
$\{0,39,257,323\}$, &
$\{0,40,260,325\}$, &
$\{0,41,263,327\}$,\\
$\{0,43,77,422\}$, &
$\{0,56,92,403\}$, &
$\{0,57,274,406\}$, &
$\{0,76,196,391\}$, &
$\{0,80,210,382\}$,\\
$\{0,83,171,419\}$, &
$\{0,94,129,236\}$, &
$\{0,96,262,368\}$, &
$\{0,100,169,381\}$, &
$\{0,105,213,351\}$,\\
$\{0,118,167,295\}$, &
$\{0,122,224,350\}$, &
$\{0,137,234,374\}$, &
$\{0,144,267,338\}$, &
$\{0,145,178,240\}$,\\
$\{0,147,268,340\}$, &
$\{0,148,180,241\}$, &
$\{0,150,269,342\}$, &
$\{0,151,182,242\}$, &
$\{0,153,270,344\}$,\\
$\{0,154,184,243\}$, &
$\{0,156,271,346\}$, &
$\{0,157,186,244\}$, &
$\{0,168,175,373\}$.
\end{tabular}
\end{center}

For $t=8$, $s=53$, $n=955$. The base blocks are as follows:
\begin{center}
\begin{tabular}{lllll}
$\{0,8,401\}$, &
$\{0,9,311\}$, &
$\{0,17,117\}$, &
$\{0,31,470\}$, &
$\{0,41,476\}$,\\
$\{0,88,430\}$, &
$\{0,93,247\}$, &
$\{0,102,236\}$, &
$\{0,108,454\}$, &
$\{0,112,472\}$,\\
$\{0,118,356\}$, &
$\{0,120,433\}$, &
$\{0,123,270\}$, &
$\{0,138,329\}$, &
$\{0,142,335\}$,\\
$\{0,143,477\}$, &
$\{0,146,446\}$, &
$\{0,155,458\}$, &
$\{0,156,436\}$, &
$\{0,159,440\}$,\\
$\{0,163,377\}$, &
$\{0,166,378\}$, &
$\{0,169,379\}$, &
$\{0,172,380\}$, &
$\{0,175,381\}$,\\
$\{0,178,382\}$, &
$\{0,182,431\}$, &
$\{0,183,410\}$, &
$\{0,184,412\}$, &
$\{0,185,414\}$,\\
$\{0,186,416\}$, &
$\{0,187,418\}$, &
$\{0,188,420\}$, &
$\{0,190,450\}$, &
$\{0,192,427\}$,\\
$\{0,195,395\}$, &
$\{0,196,467\}$, &
$\{0,202,441\}$, &
$\{0,216,456\}$, &
$\{0,223,448\}$,\\
\end{tabular}
\end{center}

For $t=9$, $s=59$, $n=1063$. The base blocks are as follows:
\begin{center}
\begin{tabular}{lllll}
$\{0,36,152\}$, &
$\{0,44,445\}$, &
$\{0,46,420\}$, &
$\{0,55,458\}$, &
$\{0,63,161\}$,\\
$\{0,72,377\}$, &
$\{0,106,482\}$, &
$\{0,107,388\}$, &
$\{0,112,395\}$, &
$\{0,114,335\}$,\\
$\{0,118,338\}$, &
$\{0,124,484\}$, &
$\{0,126,340\}$, &
$\{0,133,304\}$, &
$\{0,135,451\}$,\\
$\{0,136,378\}$, &
$\{0,137,488\}$, &
$\{0,138,456\}$, &
$\{0,146,487\}$, &
$\{0,150,439\}$,\\
$\{0,156,372\}$, &
$\{0,160,431\}$, &
$\{0,168,390\}$, &
$\{0,170,485\}$, &
$\{0,173,437\}$,\\
$\{0,174,453\}$, &
$\{0,177,450\}$, &
$\{0,181,407\}$, &
$\{0,183,424\}$, &
$\{0,186,425\}$,\\
$\{0,189,426\}$, &
$\{0,192,427\}$, &
$\{0,195,428\}$, &
$\{0,198,429\}$, &
$\{0,201,430\}$,\\
$\{0,206,461\}$, &
$\{0,207,463\}$, &
$\{0,208,465\}$, &
$\{0,209,467\}$, &
$\{0,210,469\}$,\\
\end{tabular}
\end{center}

\section{Lemma \ref{s21}}\label{app-B}
The parameters and the base blocks are listed below.\\

\scriptsize
\noindent
(2) For $t=0$, $s=1$, $n=25$. The base blocks are listed as follows:
\begin{center}
\begin{tabular}{llll}
$\{0,6,8\}$,&
$\{0,10,11\}$,&
$\{0,3,7,12\}$.
\end{tabular}
\end{center}

\noindent
(3) For $t=0$, $s=2$, $n=49$. The base blocks are listed as follows:
\begin{center}
\begin{tabular}{lllll}
$\{0,11,13\}$,&
$\{0,15,19\}$,&
$\{0,17,20\}$,&
$\{0,22,23\}$,&
$ \{0,5,12,21\}$,\\
$\{0,6,14,24\}$.
\end{tabular}
\end{center}

\noindent
(4) For $t=0$, $s=3$, $n=73$. The base blocks are listed as follows:
\begin{center}
\begin{tabular}{llllll}
$\{0,16,22\}$,&
$\{0,18,20\}$,&
$\{0,24,28\}$,&
$\{0,26,31\}$,&
$\{0,29,32\}$,\\
$\{0,34,35\}$,&
$ \{0,7,17,30\}$,&
$\{0,8,19,33\}$,&
$\{0,9,21,36\}$.
\end{tabular}
\end{center}

\noindent
(5) For $t=0$, $s=4$, $n=97$. The base blocks are listed as follows:
\begin{center}
\begin{tabular}{lllll}
$\{0,1,23\}$, &
$\{0,2,36\}$, &
$\{0,5,47\}$, &
$\{0,6,38\}$, &
$\{0,7,21\}$,\\
$\{0,13,39\}$, &
$\{0,15,45\}$, &
$\{0,18,46\}$, &
$\{0,3,27,43\}$, &
$\{0,9,19,44\}$, \\
$\{0,11,31,48\}$, &
$\{0,8,12,41\}$.
\end{tabular}
\end{center}

\noindent
(6) For $t=0$, $s=5$, $n=121$. The base blocks are listed as follows:
\begin{center}
\begin{tabular}{lllll}
$\{0,2,52\}$, &
$\{0,4,51\}$, &
$\{0,7,36\}$, &
$\{0,9,46\}$, &
$\{0,12,60\}$,\\
$\{0,13,54\}$, &
$\{0,15,58\}$, &
$\{0,17,44\}$, &
$\{0,25,57\}$, &
$\{0,28,59\}$,\\
$\{0,3,42,56\}$, &
$\{0,11,34,35\}$, &
$\{0,19,40,45\}$, &
$\{0,20,30,38\}$, &
$\{0,33,49,55\}$.
\end{tabular}
\end{center}

\noindent
(7) For $t=0$, $s=6$, $n=145$. The base blocks are listed as follows:
\begin{center}
\begin{tabular}{llllll}
$\{0,1,68\}$,&
$\{0,2,35\}$,&
$\{0,3,61\}$,&
$\{0,4,43\}$,&
$\{0,5,70\}$,\\
$\{0,6,53\}$,&
$\{0,7,56\}$,&
$\{0,8,45\}$,&
$\{0,9,64\}$,&
$\{0,10,41\}$,\\
$\{0,11,62\}$,&
$\{0,12,71\}$,&
$\{0,15,36,63\}$,&
$\{0,16,38,66\}$,&
$\{0,17,40,69\}$,\\
$\{0,18,42,72\}$,&
$\{0,13,32,57\}$,&
$\{0,14,34,60\}$.
\end{tabular}
\end{center}

\noindent
(8) For $t=0$, $s=7$, $n=169$. The base blocks are listed as follows:
\begin{center}
\begin{tabular}{llllll}
$\{0,1,83\}$,&
$\{0,2,76\}$,&
$\{0,3,71\}$,&
$\{0,4,40\}$,&
$\{0,5,67\}$,\\
$\{0,6,58\}$,&
$\{0,7,80\}$,&
$\{0,8,50\}$,&
$\{0,9,79\}$,&
$\{0,10,48\}$,\\
$\{0,11,65\}$,&
$\{0,12,56\}$,&
$\{0,13,77\}$,&
$\{0,14,60\}$,&
$\{0,18,43,75\}$,\\
$\{0,19,45,78\}$,&
$\{0,20,47,81\}$,&
$\{0,21,49,84\}$,&
$\{0,15,37,66\}$,&
$\{0,16,39,69\}$,\\
$\{0,17,41,72\}$.
\end{tabular}
\end{center}

\noindent
(9) For $t=0$, $s=8$, $n=193$. The base blocks are listed as follows:
\begin{center}
\begin{tabular}{lllll}
$\{0,4,64\}$, &
$\{0,7,72\}$, &
$\{0,8,66\}$, &
$\{0,9,63\}$, &
$\{0,12,53\}$,\\
$\{0,13,69\}$, &
$\{0,19,81\}$, &
$\{0,20,88\}$, &
$\{0,21,71\}$, &
$\{0,23,78\}$,\\
$\{0,24,94\}$, &
$\{0,25,74\}$, &
$\{0,29,61\}$, &
$\{0,33,80\}$, &
$\{0,36,82\}$,\\
$\{0,39,87\}$, &
$\{0,5,31,45\}$, &
$\{0,6,73,91\}$, &
$\{0,10,93,96\}$, &
$\{0,11,38,95\}$, \\
$\{0,30,52,89\}$,&
$\{0,34,76,77\}$, &
$\{0,35,51,79\}$, &
$\{0,75,90,92\}$.
\end{tabular}
\end{center}

\noindent
(10) For $t=0$, $s=9$, $n=217$. The base blocks are listed as follows:
\begin{center}
\begin{tabular}{lllll}
$\{0,2,107\}$, &
$\{0,3,85\}$, &
$\{0,6,76\}$, &
$\{0,7,88\}$, &
$\{0,9,66\}$,\\
$\{0,10,99\}$, &
$\{0,14,94\}$, &
$\{0,18,54\}$, &
$\{0,20,60\}$, &
$\{0,24,92\}$,\\
$\{0,28,86\}$, &
$\{0,33,95\}$, &
$\{0,34,72\}$, &
$\{0,39,104\}$, &
$\{0,43,102\}$,\\
$\{0,44,93\}$, &
$\{0,50,101\}$, &
$\{0,53,108\}$, &
$\{0,1,79,98\}$, &
$\{0,13,84,100\}$, \\
$\{0,15,45,106\}$, &
$\{0,22,27,96\}$, &
$\{0,32,63,67\}$,&
$\{0,41,52,64\}$, &
$\{0,46,75,83\}$, \\
$\{0,48,73,90\}$, &
$\{0,56,77,103\}$.
\end{tabular}
\end{center}

\noindent
(12) For $t=0$, $s=11$, $n=265$. The base blocks are listed as follows:
\begin{center}
\begin{tabular}{lllll}
$\{0,3,115\}$, &
$\{0,7,66\}$, &
$\{0,8,98\}$, &
$\{0,11,113\}$, &
$\{0,12,130\}$,\\
$\{0,16,117\}$, &
$\{0,17,92\}$, &
$\{0,18,80\}$, &
$\{0,19,88\}$, &
$\{0,20,84\}$,\\
$\{0,22,132\}$, &
$\{0,24,67\}$, &
$\{0,27,108\}$, &
$\{0,29,116\}$, &
$\{0,30,71\}$,\\
$\{0,33,89\}$, &
$\{0,34,74\}$, &
$\{0,37,94\}$, &
$\{0,45,99\}$, &
$\{0,49,126\}$,\\
$\{0,51,104\}$, &
$\{0,52,128\}$, &
$\{0,1,107,122\}$, &
$\{0,2,97,125\}$, &
$\{0,5,68,114\}$, \\
$\{0,9,32,79\}$, &
$\{0,13,85,124\}$,&
$\{0,26,119,129\}$, &
$\{0,31,91,127\}$, &
$\{0,44,50,105\}$, \\
$\{0,48,73,131\}$, &
$\{0,65,86,100\}$,&
$\{0,78,82,120\}$.
\end{tabular}
\end{center}

\section{Lemma \ref{s12}}\label{app-C}
The parameters and the base blocks are listed below.\\

\noindent
(1) For $t=1$, $s=2$, $n=61$. The base blocks are as follows:
\begin{center}
\begin{tabular}{lllll}
$\{0,2,26\}$, &
$\{0,11,25\}$, &
$\{0,1,10,29\}$, &
$\{0,3,15,21\}$, &
$\{0,4,20,27\}$,\\
$\{0,8,13,30\}$.
\end{tabular}
\end{center}

For $t=2$, $s=4$, $n=121$. The base blocks are as follows:
\begin{center}
\begin{tabular}{lllll}
$\{0,1,47\}$, &
$\{0,5,33\}$, &
$\{0,8,42\}$, &
$\{0,15,55\}$, &
$\{0,2,45,56\}$,\\
$\{0,3,39,52\}$, &
$\{0,4,35,57\}$, &
$\{0,6,16,30\}$, &
$\{0,7,25,51\}$, &
$\{0,9,32,59\}$,\\
$\{0,12,41,60\}$, &
$\{0,20,37,58\}$.
\end{tabular}
\end{center}

For $t=3$, $s=6$, $n=181$. The base blocks are as follows:
\begin{center}
\begin{tabular}{lllll}
$\{0,5,7\}$, &
$\{0,49,73\}$, &
$\{0,50,60\}$, &
$\{0,54,82\}$, &
$\{0,55,80\}$,\\
$\{0,75,87\}$, &
$\{0,11,43,69\}$, &
$\{0,17,70,83\}$, &
$\{0,20,68,71\}$, &
$\{0,21,62,78\}$,\\
$\{0,22,67,86\}$, &
$\{0,23,79,88\}$, &
$\{0,31,61,90\}$, &
$\{0,37,38,72\}$, &
$\{0,40,76,84\}$,\\
$\{0,46,52,85\}$, &
$\{0,47,74,89\}$, &
$\{0,63,77,81\}$.
\end{tabular}
\end{center}

\noindent
(2) For $t=0$, $s=1$, $n=31$. The base blocks are as follows:
\begin{center}
\begin{tabular}{lllll}
$\{0,3,12\}$, &
$\{0,1,11,15\}$, &
$\{0,5,7,13\}$.
\end{tabular}
\end{center}

For $t=1$, $s=3$, $n=91$. The base blocks are as follows:
\begin{center}
\begin{tabular}{lllll}
$\{0,8,41\}$, &
$\{0,12,42\}$, &
$\{0,13,32\}$, &
$\{0,2,3,38\}$, &
$\{0,4,22,31\}$,\\
$\{0,5,34,45\}$, &
$\{0,6,26,43\}$, &
$\{0,14,24,39\}$, &
$\{0,16,23,44\}$.
\end{tabular}
\end{center}

For $t=2$, $s=5$, $n=151$. The base blocks are as follows:
\begin{center}
\begin{tabular}{lllll}
$\{0,3,58\}$, &
$\{0,7,42\}$, &
$\{0,14,53\}$, &
$\{0,15,43\}$, &
$\{0,17,61\}$,\\
$\{0,1,51,74\}$, &
$\{0,2,22,69\}$, &
$\{0,5,31,71\}$, &
$\{0,8,56,68\}$, &
$\{0,9,45,72\}$,\\
$\{0,10,34,64\}$, &
$\{0,13,19,65\}$, &
$\{0,16,57,75\}$, &
$\{0,21,32,70\}$, &
$\{0,25,29,62\}$.
\end{tabular}
\end{center}

For $t=3$, $s=7$, $n=211$. The base blocks are as follows:
\begin{center}
\begin{tabular}{lllll}
$\{0,2,76\}$, &
$\{0,5,95\}$, &
$\{0,9,77\}$, &
$\{0,18,57\}$, &
$\{0,29,80\}$,\\
$\{0,34,87\}$, &
$\{0,44,89\}$, &
$\{0,1,22,103\}$, &
$\{0,3,86,101\}$, &
$\{0,4,20,82\}$,\\
$\{0,7,48,72\}$, &
$\{0,10,66,85\}$, &
$\{0,12,55,104\}$, &
$\{0,13,50,97\}$, &
$\{0,14,46,105\}$,\\
$\{0,17,71,96\}$, &
$\{0,23,63,93\}$, &
$\{0,26,64,99\}$, &
$\{0,27,33,94\}$, &
$\{0,28,36,88\}$,\\
$\{0,31,42,100\}$.
\end{tabular}
\end{center}

For $t=4$, $s=9$, $n=271$. The base blocks are as follows:
\begin{center}
\begin{tabular}{lllll}
$\{0,7,114\}$, &
$\{0,10,97\}$, &
$\{0,11,77\}$, &
$\{0,15,83\}$, &
$\{0,36,84\}$,\\
$\{0,45,102\}$, &
$\{0,47,119\}$, &
$\{0,49,104\}$, &
$\{0,52,121\}$, &
$\{0,1,61,112\}$,\\
$\{0,3,73,129\}$, &
$\{0,5,118,127\}$, &
$\{0,8,75,94\}$, &
$\{0,12,50,93\}$, &
$\{0,13,98,116\}$,\\
$\{0,14,58,134\}$, &
$\{0,20,46,135\}$, &
$\{0,21,100,131\}$, &
$\{0,22,64,117\}$, &
$\{0,23,27,132\}$,\\
$\{0,24,40,130\}$, &
$\{0,25,59,124\}$, &
$\{0,28,30,108\}$, &
$\{0,29,92,125\}$, &
$\{0,32,71,133\}$,\\
$\{0,35,41,123\}$, &
$\{0,37,54,128\}$.
\end{tabular}
\end{center}

For $t=5$, $s=11$, $n=331$. The base blocks are as follows:
\begin{center}
\begin{tabular}{lllll}
$\{0,57,112\}$, &
$\{0,72,108\}$, &
$\{0,76,123\}$, &
$\{0,80,157\}$, &
$\{0,81,118\}$,\\
$\{0,86,107\}$, &
$\{0,88,127\}$, &
$\{0,105,156\}$, &
$\{0,106,120\}$, &
$\{0,109,162\}$,\\
$\{0,115,149\}$, &
$\{0,17,138,151\}$, &
$\{0,20,153,160\}$, &
$\{0,24,52,116\}$, &
$\{0,25,54,119\}$,\\
$\{0,26,56,122\}$, &
$\{0,31,126,128\}$, &
$\{0,32,125,130\}$, &
$\{0,33,124,132\}$, &
$\{0,38,113,148\}$,\\
$\{0,41,111,114\}$, &
$\{0,45,135,146\}$, &
$\{0,46,89,129\}$, &
$\{0,58,142,143\}$, &
$\{0,67,141,145\}$,\\
$\{0,68,137,147\}$, &
$\{0,71,131,158\}$, &
$\{0,82,100,144\}$, &
$\{0,102,150,165\}$, &
$\{0,103,152,164\}$,\\
$\{0,104,154,163\}$, &
$\{0,117,136,159\}$, &
$\{0,139,155,161\}$.
\end{tabular}
\end{center}

For $t=6$, $s=13$, $n=391$. The base blocks are as follows:
\begin{center}
\begin{tabular}{lllll}
$\{0,55,104\}$, &
$\{0,69,135\}$, &
$\{0,100,190\}$, &
$\{0,101,185\}$, &
$\{0,125,187\}$,\\
$\{0,126,186\}$, &
$\{0,127,191\}$, &
$\{0,134,161\}$, &
$\{0,137,140\}$, &
$\{0,151,170\}$,\\
$\{0,157,189\}$, &
$\{0,162,184\}$, &
$\{0,182,188\}$, &
$\{0,20,164,180\}$, &
$\{0,28,61,136\}$,\\
$\{0,29,63,139\}$, &
$\{0,30,65,142\}$, &
$\{0,31,67,145\}$, &
$\{0,37,150,152\}$, &
$\{0,38,149,154\}$,\\
$\{0,39,148,156\}$, &
$\{0,40,147,158\}$, &
$\{0,41,143,169\}$, &
$\{0,43,129,146\}$, &
$\{0,45,133,175\}$,\\
$\{0,50,97,141\}$, &
$\{0,53,159,173\}$, &
$\{0,54,105,153\}$, &
$\{0,79,168,172\}$, &
$\{0,80,167,174\}$,\\
$\{0,81,166,176\}$, &
$\{0,82,165,178\}$, &
$\{0,92,138,163\}$, &
$\{0,98,119,171\}$, &
$\{0,121,177,195\}$,\\
$\{0,122,179,194\}$, &
$\{0,123,181,193\}$, &
$\{0,124,183,192\}$, &
$\{0,131,132,155\}$.
\end{tabular}
\end{center}

\section{Lemma \ref{s31}}\label{app-D}
The parameters and the base blocks are listed below.\\

\noindent
(1)
For $t=1$, $s=2$, $n=61$. The base blocks are as follows:
\begin{center}
\begin{tabular}{lllll}
$\{0,6,26\}$, &
$\{0,7,21\}$, &
$\{0,8,24\}$, &
$\{0,9,28\}$, &
$\{0,10,25\}$,\\
$\{0,11,23\}$, &
$\{0,1,3,30\}$, &
$\{0,4,17,22\}$.
\end{tabular}
\end{center}

\noindent
(2) For $t=0$, $s=1$, $n=31$. The base blocks are as follows:
\begin{center}
\begin{tabular}{llll}
$\{0,1,8\}$,&
$ \{0,2,14\}$,&
$\{0,3,13\}$,&
$\{0,4,9,15\}$.\\
\end{tabular}
\end{center}

For $t=1$, $s=3$, $n=91$. The base blocks are as follows:
\begin{center}
\begin{tabular}{lllll}
$\{0,5,28\}$, &
$\{0,7,41\}$, &
$\{0,8,21\}$, &
$\{0,10,42\}$, &
$\{0,11,30\}$,\\
$\{0,12,45\}$, &
$\{0,14,39\}$, &
$\{0,15,44\}$, &
$\{0,16,40\}$, &
$\{0,2,3,38\}$,\\
$\{0,4,22,31\}$, &
$\{0,6,26,43\}$.
\end{tabular}
\end{center}

\section{Lemma \ref{s13}}\label{app-E}
The parameters and the base blocks are listed below.\\

For $t=1$,  $n=43$. The base blocks are as follows:
\begin{center}
\begin{tabular}{lllll}
$\{0,1,18\}$, &
$\{0,8,10,21\}$, &
$\{0,3,7,19\}$, &
$\{0,5,14,20\}$.
\end{tabular}
\end{center}

For $t=2$,  $n=85$. The base blocks are as follows:
\begin{center}
\begin{tabular}{lllll}
$\{0,2,17\}$, &
$\{0,14,37\}$, &
$\{0,1,25,41\}$, &
$\{0,5,26,36\}$, &
$\{0,8,30,42\}$,\\
$\{0,6,19,39\}$, &
$\{0,3,7,35\}$, &
$\{0,9,27,38\}$.
\end{tabular}
\end{center}

\section{Lemma \ref{s11}}\label{app-F}
\noindent
(1)
\begin{center}
\textbf{Positive differences from the first family $6t-12$ base blocks in Lemma \ref{s11} (1)}\vspace{0.2cm}
\begin{tabular}{|c|c|c|c|c|c|}
\hline
\(\Delta A_{1,i}^{+}\) & \(\Delta A_{1}^{+}\) & \(\Delta A_{2,i}^{+}\) & \(\Delta A_{2}^{+}\) & \(\Delta A_{3,i}^{+}\) & \(\Delta A_{3}^{+}\) \\
\hline
\(47t-2i-5\) & \([45t-1,\,47t-7]_{2}\)
& \(3t-3i+2\) & \([8,\,3t-1]_{3}\)
& \(32t+2i\) & \([32t+2,\,34t-4]_{2}\) \\

\(54t-i-4\) & \([53t-2,\,54t-5]_{1}\)
& \(15t-i\) & \([14t+2,\,15t-1]_{1}\)
& \(44t+i-2\) & \([44t-1,\,45t-4]_{1}\) \\

\(7t+i+1\) & \([7t+2,\,8t-1]_{1}\)
& \(12t+2i-2\) & \([12t,\,14t-6]_{2}\)
& \(12t-i-2\) & \([11t,\,12t-3]_{1}\) \\
\hline
\(\Delta A_{4,i}^{+}\) & \(\Delta A_{4}^{+}\) & \(\Delta A_{5,i}^{+}\) & \(\Delta A_{5}^{+}\) & \(\Delta A_{6,i}^{+}\) & \(\Delta A_{6}^{+}\) \\
\hline
\(20t+3i\) & \([20t+3,\,23t-6]_{3}\)
& \(23t+i-2\) & \([23t-1,\,24t-4]_{1}\)
& \(35t+3i-1\) & \([35t+2,\,38t-7]_{3}\) \\

\(47t+i\) & \([47t+1,\,48t-2]_{1}\)
& \(51t+2i\) & \([51t+2,\,53t-4]_{2}\)
& \(51t+2i+1\) & \([51t+3,\,53t-3]_{2}\) \\

\(27t-2i\) & \([25t+4,\,27t-2]_{2}\)
& \(28t+i+2\) & \([28t+3,\,29t]_{1}\)
& \(16t-i+2\) & \([15t+4,\,16t+1]_{1}\) \\
\hline
\end{tabular}
\end{center}

\begin{center}
\textbf{Positive differences from the second family $6t-12$ base blocks in Lemma \ref{s11} (1)}\vspace{0.2cm}
\begin{tabular}{|c|c|c|c|c|c|}
\hline
\(\Delta B_{1,i}^{+}\) & \(\Delta B_{1}^{+}\)
& \(\Delta B_{2,i}^{+}\) & \(\Delta B_{2}^{+}\)
& \(\Delta B_{3,i}^{+}\) & \(\Delta B_{3}^{+}\) \\
\hline
\(3i\) & \([3,\,3t-6]_{3}\)
& \(3i+1\) & \([4,\,3t-5]_{3}\)
& \(20t+3i+2\) & \([20t+5,\,23t-4]_{3}\) \\

\(18t+i\) & \([18t+1,\,19t-2]_{1}\)
& \(30t+2i+1\) & \([30t+3,\,32t-3]_{2}\)
& \(25t+2i+1\) & \([25t+3,\,27t-3]_{2}\) \\

\(42t+2i\) & \([42t+2,\,44t-4]_{2}\)
& \(50t+i\) & \([50t+1,\,51t-2]_{1}\)
& \(34t+i+1\) & \([34t+2,\,35t-1]_{1}\) \\

\(18t-2i\) & \([16t+4,\,18t-2]_{2}\)
& \(30t-i\) & \([29t+2,\,30t-1]_{1}\)
& \(5t-i-1\) & \([4t+1,\,5t-2]_{1}\) \\

\(42t-i\) & \([41t+2,\,42t-1]_{1}\)
& \(50t-2i-1\) & \([48t+3,\,50t-3]_{2}\)
& \(14t-2i-1\) & \([12t+3,\,14t-3]_{2}\) \\

\(24t+i\) & \([24t+1,\,25t-2]_{1}\)
& \(20t-i-1\) & \([19t+1,\,20t-2]_{1}\)
& \(9t-i\) & \([8t+2,\,9t-1]_{1}\) \\
\hline
\(\Delta B_{4,i}^{+}\) & \(\Delta B_{4}^{+}\)
& \(\Delta B_{5,i}^{+}\) & \(\Delta B_{5}^{+}\)
& \(\Delta B_{6,i}^{+}\) & \(\Delta B_{6}^{+}\) \\
\hline
\(20t+3i+1\) & \([20t+4,\,23t-5]_{3}\)
& \(3t+i\) & \([3t+1,\,4t-2]_{1}\)
& \(5t+i+1\) & \([5t+2,\,6t-1]_{1}\) \\

\(38t+i\) & \([38t+1,\,39t-2]_{1}\)
& \(35t+3i+1\) & \([35t+4,\,38t-5]_{3}\)
& \(35t+3i+3\) & \([35t+6,\,38t-3]_{3}\) \\

\(48t+2i\) & \([48t+2,\,50t-4]_{2}\)
& \(42t+2i+1\) & \([42t+3,\,44t-3]_{2}\)
& \(45t+2i+2\) & \([45t+4,\,47t-2]_{2}\) \\

\(18t-2i-1\) & \([16t+3,\,18t-3]_{2}\)
& \(32t+2i+1\) & \([32t+3,\,34t-3]_{2}\)
& \(30t+2i+2\) & \([30t+4,\,32t-2]_{2}\) \\

\(28t-i-1\) & \([27t+1,\,28t-2]_{1}\)
& \(39t+i+1\) & \([39t+2,\,40t-1]_{1}\)
& \(40t+i+1\) & \([40t+2,\,41t-1]_{1}\) \\

\(10t+i\) & \([10t+1,\,11t-2]_{1}\)
& \(7t-i\) & \([6t+2,\,7t-1]_{1}\)
& \(10t-i-1\) & \([9t+1,\,10t-2]_{1}\) \\
\hline
\end{tabular}
\end{center}

\begin{center}
\textbf{Positive differences from the remaining scattered 24 base blocks in Lemma \ref{s11} (1)}\vspace{0.2cm}
\begin{tabular}{|c|c|}
\hline
\(\{40t,\,54t-4,\,14t-4\}\)
& \(\{28t+1,\,42t+1,\,47t,\,14t,\,19t-1,\,5t-1\}\) \\
\hline
\(\{45t-3,\,45t+2,\,5\}\)
& \(\{20t,\,48t,\,54t,\,28t,\,34t,\,6t\}\) \\
\hline
\(\{41t+1,\,45t,\,4t-1\}\)
& \(\{11t-1,\,41t,\,51t,\,30t+1,\,40t+1,\,10t\}\) \\
\hline
\(\{35t,\,38t-2,\,3t-2\}\)
& \(\{30t+2,\,42t,\,48t+1,\,12t-2,\,18t-1,\,6t+1\}\) \\
\hline
\(\{24t-1,\,39t+1,\,15t+2\}\)
& \(\{18t,\,50t-1,\,50t,\,32t-1,\,32t,\,1\}\) \\
\hline
\(\{45t-2,\,50t-2,\,5t\}\)
& \(\{27t-1,\,39t,\,51t-1,\,12t+1,\,24t,\,12t-1\}\) \\
\hline
\(\{15t,\,29t+1,\,14t+1\}\)
& \(\{7t,\,54t-3,\,54t-1,\,47t-3,\,47t-1,\,2\}\) \\
\hline
\(\{34t-1,\,38t-1,\,4t\}\)
& \(\{23t-3,\,38t,\,48t-1,\,15t+3,\,25t+2,\,10t-1\}\) \\
\hline
\(\{25t-1,\,28t-1,\,3t\}\)
& \(\{14t-1,\,34t-2,\,39t-1,\,20t-1,\,25t,\,5t+1\}\) \\
\hline
\(\{27t,\,35t+1,\,8t+1\}\)
& \(\{20t+2,\,28t+2,\,35t+3,\,8t,\,15t+1,\,7t+1\}\) \\
\hline
\(\{32t+1,\,51t+1,\,19t\}\)
& \(\{24t-3,\,44t-2,\,47t-5,\,20t+1,\,23t-2,\,3t-3\}\) \\
\hline
\(\{25t+1,\,34t+1,\,9t\}\)
& \(\{24t-2,\,38t-4,\,54t-2,\,14t-2,\,30t,\,16t+2\}\) \\
\hline
\end{tabular}
\end{center}

\noindent
(2)

\textbf{The verification program of an $(n,\{3,4\},1,Q)$-GDF.}

(We take the $(109,\{3,4\},1,(\tfrac12, \tfrac12))$-GDF as an example.)

\begin{verbatim}
from fractions import Fraction
n=  109 # this is n in the paper
L = [[0,33,34],[0,43,49],[0,39,47],[0,20,36],[0,28,45],[0,30,51],
[0,35,50,54],[0,11,48,53],[0,29,31,38],[0,18,41,44],[0,27,40,52],[0,22,32,46]] # the base blocks
N3=[]
for a in L:
    if len(a) == 3:
        N3.append(a)
#print(N3,len(N3))

N4=[]
for a in L:
    if len(a) == 4:
        N4.append(a)
#print(N4,len(N4))
print(f"({Fraction(len(N3), len(N3)+len(N4))}) : ({Fraction(len(N4), len(N3)+len(N4))})")


M = []
for b in L:
    for i in range(len(b)):
        for j in range(len(b)):
            if i != j:
                d = b[i] - b[j]
                if d in range(-int(n/2), int(n/2)+1):
                    M.append(d)
#print('All differences are:', M)  # find all differences
if len(set(M)) != len(M):
    print("Error: repeated differences")
elif len(M) != n - 1:
    print("Error: missing differences")
else:
    print("True")
# Check if there are any identical differences.
print('The number of distinct differences is:', len(M)) # Output the value of M
\end{verbatim}
\vspace{0.3cm}

\textbf{The output result is:}

$(1/2):(1/2)$

True

The number of distinct differences is: 108
\vspace{0.3cm}

This  indicates that it covers all non-zero elements $[-54,54]\backslash\{0\}$.
\vspace{1cm}

\end{document}